\documentclass[11pt,reqno]{amsart}
\usepackage[T1]{fontenc}
\usepackage{lmodern}
\usepackage{mathrsfs}
\usepackage{amsmath,amssymb,mathtools}
\usepackage[margin=1.1in]{geometry}
\usepackage[colorlinks=true,linkcolor=blue,citecolor=red,urlcolor=black]{hyperref}
\hypersetup{pdftitle={The critical case of the spherical and Euclidean multi-bubble inequalities}}

\makeatletter

\renewcommand{\@setkeywords}{\textit{Keywords:}\enspace\@keywords\@addpunct.}
\makeatother
\newcommand{\R}{\mathbb R}
\newcommand{\Sph}{\mathbb S}
\newcommand{\Hyp}{\mathbb H}
\newcommand{\dd}{\mathrm d}
\newcommand{\B}{\mathbb B}
\newcommand{\D}{\mathbf D}
\newcommand{\M}{\mathbf M}
\newcommand{\cH}{\mathcal H}
\newcommand{\one}{\mathbf 1}
\DeclareMathOperator{\tr}{tr}
\newtheorem{theorem}{Theorem}[section]
\newtheorem{lemma}[theorem]{Lemma}
\newtheorem*{conjecture}{Conjecture}
\newtheorem{proposition}[theorem]{Proposition}

\theoremstyle{remark}

\numberwithin{equation}{section}
\allowdisplaybreaks[2]
\title[The critical case of the multi-bubble inequalities]{The critical case of the spherical and Euclidean multi-bubble inequalities}
\author[ZHE-FENG XU]{ZHE-FENG XU}
\address{SISSA,
VIA BONOMEA 265,
34136 TRIESTE, ITALY}
\email{zxu@sissa.it}
\date{\today}

\begin{document}

\begin{abstract}
The spherical and Euclidean multi-bubble conjectures, formulated in the 1990s, assert that standard bubbles are the unique perimeter minimizers among all $(q-1)$-bubbles with prescribed volumes whenever $2\leq q\leq n+2$. In this paper, we confirm these two conjectures for all $n\geq2$ and arbitrary positive prescribed volumes, including the critical case $q=n+2$. We derive a sharp first-moment inequality for arbitrary spherical clusters with prescribed volumes by proving that the square of a balanced support functional is concave in the Gram matrix of the sites. A comparison argument along M\"obius orbits then yields spherical optimality and rigidity. Stereographic approximation gives the Euclidean inequality, and a barrier argument establishes rigidity.
\end{abstract}
\maketitle

\section{Introduction}
\subsection{Background}
The \emph{multi-bubble isoperimetric problem} asks for a partition of a Riemannian manifold $(M^n,g,\cH^n)$ into cells of prescribed volumes while minimizing the total area of their interfaces. Given an integer $q\geq 2$, we call a measurable partition $\Omega= (\Omega_1,\ldots,\Omega_q)$ into sets of locally finite perimeter (identified up to null sets) a \emph{$q$-cluster}, and define its \emph{total perimeter} by
\begin{equation}\label{def of perimeter}
P(\Omega):=\frac12\sum_{i=1}^q\operatorname{Per}(\Omega_i)=\sum_{1\leq i<j \leq q}\cH^{n-1}(\Sigma_{ij}),
\end{equation}
where $\operatorname{Per}$ stands for the perimeter of a set, $\Sigma_{ij}:=\partial^*\Omega_i\cap\partial^*\Omega_j$ is the $(n-1)$-dimensional interface separating cell $i$ from cell $j$, and $\partial^*\Omega_i$ denotes the reduced boundary of $\Omega_i$; see \cite[Chapter~15]{Maggi}. On the unit sphere $\Sph^n\subset\R^{n+1}$, the volumes of all $q$ cells are fixed; in $\R^n$, the $q$-th cell serves as an unbounded exterior region while the remaining $q-1$ cells carry prescribed finite volumes. Under this convention, a \emph{$k$-bubble} consists of $q=k+1$ cells, with $q=2$ recovering the classical isoperimetric problem for a single region. 

For $2\leq q\leq n+2$, the equal-volume standard $(q-1)$-bubble on $\Sph^n$ is the $q$-cluster $\Omega$ obtained by intersecting $\Sph^n$ with the \emph{Voronoi cells} of $q$ equidistant points in $\Sph^n$. A \emph{standard spherical bubble} is a M\"obius image of this partition. Its stereographic projection from a point in the interior of its last cell is a \emph{standard Euclidean bubble}, whose first $q-1$ cells are bounded. For these definitions and their equivalent formulations, see \cite[Introduction and Section~3.6]{MNPlateau}. These are the competitors proposed in Sullivan's multi-bubble conjectures. The restriction $q\leq n+2$ is the range in which the generating regular simplex can be realized in $\R^{n+1}$.

Denote
\[
 s_n:=\cH^n(\Sph^n) \quad \mathrm{and}\quad \Delta_q(s_n):=\{v\in(0,\infty)^q:\ \textstyle\sum_i v_i=s_n\}.
\]
For each $v\in\Delta_q(s_n)$, there is a unique standard spherical bubble with volume vector $v$, up to an orthogonal transformation of $\R^{n+1}$ \cite[Corollary 10.12]{MNActa}. Denote its perimeter by $J^S_q(v)$. Similarly, let $J_k^E(v)$ be the perimeter of the standard Euclidean $k$-bubble with volume vector $v\in(0,\infty)^k$; existence and uniqueness within this family were proved by Montesinos Amilibia~\cite{Montesinos}. We now recall the following two multi-bubble isoperimetric conjectures; see \cite[Problem~2]{SullivanMorgan} for the Euclidean formulation and \cite[Introduction]{MNActa} for both formulations.
\begin{conjecture}[Multi-Bubble Isoperimetric Conjecture on $\mathbb{S}^n$]
For all $n\geq2$ and $2 \leq q \leq n+2$, a standard bubble uniquely minimizes total perimeter among all $q$-clusters $\Omega$ on $\mathbb{S}^n$ with prescribed volume vector $v\in \Delta_q(s_n)$.
\end{conjecture}

\begin{conjecture}[Multi-Bubble Isoperimetric Conjecture in $\mathbb{R}^n$]
For all $n\geq2$ and $2 \leq q=k+1 \leq n+2$, a standard bubble uniquely minimizes total perimeter among all $k$-bubbles $\Omega$ in $\mathbb{R}^n$ with prescribed volume vector $v\in(0,\infty)^k$.
\end{conjecture}

For minimizing clusters, we use the open representatives of \cite[Theorem~2.4(i)]{MNActa}, for which $\partial\Omega_i=\overline{\partial^*\Omega_i}$. Throughout the paper, we identify sets that agree up to a null set.

Next, we review some of the known results on the two conjectures. For further background, we refer to the book by Morgan \cite{Morgan} and the ICM 2026 survey by Milman \cite{MilmanSurvey}.

\begin{itemize}

\item In the case of $\R^n$: the double-bubble conjecture $(q=3)$ was proved in $\R^2$ by Foisy--Alfaro--Brock--Hodges--Zimba~\cite{Foisy}; see also~\cite{MorganWichiramala,DorffLawlorSampsonWilson,CicaleseLeonardiMaggi}. In $\R^3$, Hass--Hutchings--Schlafly \cite{HassHutchingsSchlafly} and Hass--Schlafly~\cite{HassSchlafly} settled the equal-volume case, while Hutchings--Morgan--Ritor\'e--Ros~\cite{HMRR1,HMRR} proved the general case, building on~\cite{HutchingsStructure}. The result was extended to $\R^4$ by Reichardt--Heilmann--Lai--Spielman \cite{RHLS} and to all dimensions by Reichardt~\cite{Reichardt}. Lawlor~\cite{LawlorDouble} later gave an alternative proof which also treats weighted interfaces. The planar triple-bubble conjecture $(q=4)$ was proved by Wichiramala~\cite{Wichiramala}; see also~\cite{Lawlor}. The equal-area planar quadruple-bubble problem $(q=5)$ was resolved in~\cite{PaoliniTamagnini,PaoliniTortorelli}. For arbitrary volumes, Milman--Neeman~\cite{MNActa} proved optimality and uniqueness for $2\leq q\leq\min(5,n+1)$. Their subsequent work~\cite{MNPlateau} establishes the quintuple-bubble comparison $(q=6)$ for $n\geq5$, without Euclidean uniqueness.

\item In the case of $\Sph^n$: the double-bubble and triple-bubble conjectures $(q=3,4)$ on $\Sph^2$ were proved by Masters~\cite{Masters} and Lawlor~\cite{Lawlor}, respectively. Early higher-dimensional double-bubble results covered restricted volume ranges; see \cite{CottonFreeman,CorneliS3,CorneliSpheres}. The equal-volume spherical conjecture is known for all $2\leq q\leq n+2$ by conical extension of the Gaussian multi-bubble theorem~\cite{MNGaussian}. For arbitrary volumes, Milman--Neeman~\cite{MNActa} proved optimality and uniqueness for $2\leq q\leq\min(5,n+1)$, and subsequently established the quintuple-bubble theorem $(q=6)$ for $n\geq5$~\cite{MNPlateau}. Their work~\cite{MNActa} also gives spherical Voronoi structure and connectedness of minimizing cells for $2\leq q\leq n+1$.
\end{itemize}

Related results include sharp quantitative stability for planar double bubbles~\cite{CicaleseLeonardiMaggi} and, more recently, for Euclidean double bubbles in all dimensions~\cite{ZhangStability}, variational stability of standard bubbles for $n\geq3$ and $3\leq q\leq n+2$~\cite{MilmanXu}, and connectedness of the boundary of a minimizing cluster~\cite{MNConnected}. De Rosa and Tione~\cite{DeRosaTione} classified stationary double bubbles in $\R^n$ and stationary triple bubbles in $\R^3$ under the assumption that the bounded cells are convex.

Recently, Wang~\cite{Wang} proved optimality and uniqueness in both $\R^n$ and $\Sph^n$ for $n\geq2$ and $2\leq q\leq n+1$. Using a different approach, we prove optimality and uniqueness for all $n\geq2$ and $2\leq q\leq n+2$ with arbitrary prescribed positive volumes. Our main new contribution is the resolution of the critical case $q=n+2$ for $n\geq 3$, answering the question posed by Milman in \cite[Section~9, Problem~1]{MilmanSurvey}.

\subsection{Main results}
\begin{theorem}[Spherical multi-bubble inequality]\label{thm:spherical}
Let $n\geq2$ and $2\leq q\leq n+2$. Every finite-perimeter $q$-cluster $\Omega$ on $\Sph^n$ of volumes $v\in\Delta_q(s_n)$ satisfies
\[
 P(\Omega)\geq J^S_q(v).
\]
Equality holds if and only if $\Omega$ is the standard bubble of volumes $v$, up to an orthogonal transformation.
\end{theorem}

\begin{theorem}[Euclidean multi-bubble inequality]\label{thm:euclidean}
Let $n\geq2$ and $1\leq k\leq n+1$. Every finite-perimeter $k$-bubble $\Omega$ in $\R^n$ of volumes $v\in(0,\infty)^k$ satisfies
\[
 P(\Omega)\geq J^E_k(v).
\]
Equality holds if and only if $\Omega$ is the standard bubble of volumes $v$, up to a Euclidean isometry.
\end{theorem}

We now outline the proof. We first establish the spherical multi-bubble inequality and then deduce its Euclidean counterpart. For $v\in\Delta_q(s_n)$ and a centered \emph{site matrix} $\D=(d_1,\ldots,d_q)\in\R^{(n+1)\times q}$ satisfying $\sum_i d_i=0$, consider the functional
\[
\Phi_v(\D)=\inf_{\sum_i a_i=0}\left\{\int_{\Sph^n}\max_i(d_i\cdot x+a_i)\,\dd\cH^n-a\cdot v\right\},
\]
where $a=(a_1,\ldots,a_q)^\top\in\R^q$ is the \emph{offset vector}. When the columns of $\D$ are affinely independent, the infimum is attained at a unique offset vector satisfying $\sum_i a_i=0$, for which the corresponding cells have the prescribed volumes $v_i$. The key observation is that $\Phi_v(\D)^2$ is a concave function of the \emph{Gram matrix} $\D^\top \D$. Its tangent-plane inequality at the standard model, with equality only along the scaling ray, yields the sharp first-moment estimate
\begin{equation}\label{first moment}
n^2\tr\!\left(\M[-D^2J_q^S(v)]\M^\top\right)
\leq(n-1)J_q^S(v),
\end{equation}
where $\M=(M_1\,\cdots\,M_q)$ and $M_i=\int_{\Omega_i}x\,\dd\cH^n$ for a cluster $\Omega$ of volumes $v$.
Equality holds precisely for standard spherical clusters, up to orthogonal transformations. Here the Hessian is taken on the tangent space of the volume simplex, with the extension convention described
in Section~\ref{sec:model}.

The main difficulty in proving Gram concavity is to control the coupled second variations of the interfaces of the polyhedral partition inside the unit ball. Applying the Brunn--Minkowski inequality to suitable lifts of these faces gives a joint second-variation estimate for translations of the ball center and variations of the face offsets. Eliminating the offset variations reduces the desired inequality to an estimate on the cycle space of the adjacency graph. For generic offsets, the contractibility of the nerve of the partition (Lemma~\ref{Ball nerve}) allows each cycle to be filled by a triangle chain. Among all such fillings, we choose one minimizing a weighted quadratic energy. The resulting Euler--Lagrange equations, together with
the tetrahedral factorization \eqref{tetrahedron factorization}, ensure the cancellation of all tetrahedral contributions in the sum of the face inequalities. A continuity argument then removes the genericity assumption.

To establish the spherical inequality, we apply \eqref{first moment} along the M\"obius orbit of a cluster.
Writing $V(z)$ and $A(z)$ for the volume vector and total perimeter of the transformed cluster, respectively, its perimeter deficit $u(z):=A(z)-J_q^S(V(z))$ satisfies
\[
\left(\Delta_{\Hyp^{n+1}}+n-1\right)u\leq0.
\]
Induction on $q$ and boundary H\"older continuity of the standard profile give exponential decay of the negative part of $u$ at infinity, locally uniformly away from the common intersection of the cell closures. For minimizing clusters with $q\geq3$, this set is $\cH^{n-1}$-null, so hyperbolic barriers yield $u\geq0$. The strong minimum principle and the equality case of \eqref{first moment} then give spherical rigidity.

Finally, the Euclidean inequality follows from the spherical one by stereographic projection and rescaling. In the equality case, the approximation error yields $u=o(e^{-(n-1)\rho})$ along a hyperbolic geodesic ray, where $\rho$ is the hyperbolic distance from the origin. A comparison lower bound of order $e^{-(n-1)\rho}$ for nonzero nonnegative supersolutions forces $u\equiv0$, reducing Euclidean rigidity to the spherical case.

This paper is organized as follows. Section~\ref{sec:model} collects the standard-model identities and boundary continuity estimates. Section~\ref{sec:gram} develops the Gram concavity and proves the first-moment bound. Sections~\ref{sec:spherical} and \ref{sec:euclidean} establish the spherical and Euclidean comparisons, respectively.

\section{The standard spherical model}\label{sec:model}

Throughout the paper, $n\geq 2$, $2\leq q\leq n+2$ and spherical measures are unnormalized. Set
\[
 \omega_n:=\frac{\cH^{n-1}(\Sph^{n-1})}{n},
 \qquad E:=\one^\perp\subset\R^q,\qquad
 \sigma:=\cH^n|_{\Sph^n}.
\]
Here $\one=(1,\ldots,1)^{\top }$, $\one^\perp$ denotes its orthogonal complement in $\R^q$, and $\cH^n$ is the $n$-dimensional Hausdorff measure. All gradients and Hessians of the spherical perimeter profiles are taken on $E$, as are all operator inverses. An operator defined on $E$ is extended by zero on $\operatorname{span}\{\one\}$ when used as a $q\times q$ matrix. Write $\mathbf I_E:=\mathbf I_q-q^{-1}\one\one^\top$ for the identity on $E$ with this zero extension, where $\mathbf I_q$ is the $q\times q$ identity matrix. We use the convention $\Delta=\operatorname{div}\nabla$ for the Laplace--Beltrami operator. Denote by $\B^d$ and $\overline{\B}^d$ the open and closed unit balls in $\R^d$, respectively, and set $\B_r^d:=r\B^d$ for $r>0$. Denote by $O(n+1)$ the orthogonal group of $\R^{n+1}$. Set $J^S_1(s_n)=0$. 

\subsection{Basic identities} 

We recall from \cite[Section 3.6]{MNPlateau}
(see also \cite[Section 10.4]{MNActa}) that a standard spherical Voronoi $q$-cluster $\Omega^*$ admits the following parametrization:
\begin{equation}\label{parametrization}
\begin{aligned}
 \Omega_i^*:=\{x\in\Sph^n:\ c_i\cdot x+k_i<&c_j\cdot x+k_j\text{ for all }j\ne i\},\\
 \mathbf{C}^\top \mathbf{C}-\mathbf{k}\mathbf{k}^\top &=\tfrac12\mathbf I_E,
\end{aligned}
\end{equation}
where $c_i\in\R^{n+1}$, $k_i\in\R$, $\mathbf{C}=(c_1,\ldots,c_q)$, $\mathbf{C}\one=0$ and $\mathbf{k}=(k_1,\cdots,k_q)^\top\in E$. In this subsection, $J_q^S$ and its derivatives are evaluated at the volume vector of $\Omega^*$ whenever the argument is omitted. Denote 
\[ 
c_{ij}:=c_i-c_j \qquad \text{and} \qquad k_{ij}:=k_i-k_j.
\] Then $|c_{ij}|^2=1+k_{ij}^2$, and the unit normal from cell $i$ to cell $j$ on $\Sigma_{ij}^*=\partial^*\Omega_i^*
\cap\partial^*\Omega_j^*$ is $\nu_{ij}(x)=c_{ij}+k_{ij}x$ for every $x\in\Sigma_{ij}^*$. Since the cluster is standard, every pair interface has positive $(n-1)$-dimensional measure and the standard profile is smooth on $\Delta_q(s_n)$ and $\nabla J^S_q=(n-1)\mathbf{k}$ on $E$; see \cite[Proposition~3.38 and Section~7.7]{MNPlateau}.

Choose the minimum-norm solution $\xi\in\R^{n+1}$ of $\mathbf{C}^\top\xi=-\mathbf{k}$. By \eqref{parametrization},
\[
 |\xi|^2=\mathbf{k}^\top(\mathbf{C}^\top \mathbf{C})^{-1}\mathbf{k}=\frac{|\mathbf{k}|^2}{1/2+|\mathbf{k}|^2}<1.
\]
Let $e_1,\ldots,e_q$ be the standard basis vectors of $\R^q$. Define the positive function $V_\xi(x):=1-\xi\cdot x$ and the weighted graph Laplacian (see \cite[Definition 2.30 and Lemma 2.31]{MNPlateau})
\[
 \boldsymbol{\mathcal L}_{V_\xi}=\sum_{1\leq i<j\leq q}\left(\int_{\Sigma_{ij}^*}V_\xi\,\dd\cH^{n-1}\right)(e_i-e_j)(e_i-e_j)^\top,
\]
which is positive definite on $E$. With our normalization, Proposition~7.23 and equation~(7.8) in the proof of Proposition~7.25 of \cite{MNPlateau} give $-D^2 J^S_q=(n-1)\boldsymbol{\mathcal L}_{V_\xi}^{-1}$. The first-moment identities and trace identities below also follow from \cite[Proposition~7.16 and Corollary~7.17]{MNPlateau}. Here, we give a direct proof of these identities in our notation. 

\begin{lemma}
Fix $v\in\Delta_q(s_n)$ and let $\Omega^*$ be its standard bubble. Set $M_i^*:=\int_{\Omega_i^*}x\,\dd\sigma$ and $\mathbf{M}^*:=(M_1^*\,\cdots\,M_q^*)$. The following first-moment identities hold:
\begin{equation}\label{First-moment identities}
 \mathbf{B}:=-D^2 J^S_q=(n-1)\boldsymbol{\mathcal L}_{V_\xi}^{-1}>0,\qquad \mathbf{M}^*=-\frac1n \mathbf{C}\boldsymbol{\mathcal L}_{V_\xi},\qquad \mathbf{M}^*\mathbf{B}=-\frac {n-1}n \mathbf{C},
\end{equation}
together with the corresponding trace identities
\begin{equation}\label{Trace identities}
 -\tr(\mathbf{C}^\top \mathbf{M}^*)=\frac  {J^S_q}n,\qquad
 \tr(\mathbf{B}^{-1}\mathbf{C}^\top \mathbf{C})=\frac {J^S_q}{n-1}.
\end{equation}
\end{lemma}

\begin{proof}
The Hessian identity was recalled above. Fixing $1\leq i \leq q$, by the divergence theorem on $\Sph^n$ and the identity $\Delta_{\Sph^n}x=-nx$, we obtain
\begin{equation}\label{div 1}
 -nM_i^*=\sum_{j\ne i}\int_{\Sigma_{ij}^*}(c_{ij}+k_{ij}x)\,\dd\cH^{n-1}.
\end{equation}
For any $w\in\R^{n+1}$, define $\mathbf A:=\xi w^\top-w\xi^\top$. Since $\mathbf A x$ is a divergence-free tangent vector field on $\Sph^n$, the divergence theorem gives $0=\sum_{j\ne i}\int_{\Sigma_{ij}^*}\langle\mathbf A x,\nu_{ij}\rangle\,\dd\mathcal H^{n-1}.$ Substituting the expressions for $\mathbf A$ and $\nu_{ij}$ and using the arbitrariness of $w$, we obtain
\begin{equation}\label{div 2}
 \sum_{j\ne i}\int_{\Sigma_{ij}^*}
 \bigl[c_{ij}(\xi\cdot x)-(c_{ij}\cdot\xi)x\bigr]\,\dd\cH^{n-1}=0 .
\end{equation}
Combining \eqref{div 1}, \eqref{div 2} and  $c_{ij}\cdot\xi=-k_{ij}$, we obtain $\mathbf{M}^*=-\mathbf{C}\boldsymbol{\mathcal L}_{V_\xi}/n$, which in turn implies $\mathbf{M}^*\mathbf{B}=-(n-1)\mathbf{C}/n$. Since $c_{ij}\cdot x=-k_{ij}$ everywhere on the interface, taking the inner product of \eqref{div 1} with $c_i$ and summing over all $i$ produces
\[
 -n\tr(\mathbf{C}^\top \mathbf{M}^*)=
 \sum_{1\leq i<j\leq q}\int_{\Sigma_{ij}^*}c_{ij}\cdot(c_{ij}+k_{ij}x)\,\dd\cH^{n-1}=J^S_q.
\]
The remaining identity in \eqref{Trace identities} is then an immediate consequence of \eqref{First-moment identities}.
\end{proof}

\subsection{Boundary values of the model profile}

The standard profile extends continuously to the closed volume simplex $\overline{\Delta_q(s_n)}$ and agrees on each face with the corresponding lower-order profile~\cite[proof of Proposition~4.2 and discussion preceding Corollary~4.3]{MNPlateau}. We shall need a quantitative estimate for this extension.

\begin{lemma}
The function $J^S_q$ extends continuously to the boundary of $\Delta_q(s_n)$, and for any $v,w \in \overline{\Delta_q(s_n)}$,
\begin{equation}\label{holder continuous}
 \left|J^S_q(v)-J^S_q(w)\right|\leq C_{n,q}\|v-w\|_1^{(n-1)/n},
\end{equation}
where the constant $C_{n,q}$ depends only on $n$ and $q$. At a boundary point with exactly one zero component, it equals the standard $(q-1)$-cell profile obtained by deleting that component. In particular, for $i\ne j$, let $v^{i\to j}$ be obtained from $v$ by replacing $v_j$ with $v_i+v_j$ and deleting the $i$-th component. Then
\begin{equation}\label{deletion profile}
 J^S_q(v)\leq J^S_{q-1}(v^{i\to j})+C'_{n,q}v_i^{(n-1)/n},
\end{equation}
where the constant $C'_{n,q}$ depends only on $n$ and $q$.
\end{lemma}

\begin{proof}
Fix $v \in \Delta_q(s_n)$ and first suppose that $k_{ij}>0$. By \eqref{parametrization}, the $i$-th cell is contained in the spherical cap determined by $c_{ij}\cdot x\leq-k_{ij}$. By $|c_{ij}|^2=1+k_{ij}^2$, the angular radius of this cap is $\arctan(1/k_{ij})$. Since a spherical cap of angular radius $r\leq\pi/2$ has volume at most $\omega_n r^n$, we obtain $v_i\leq\omega_nk_{ij}^{-n}$. Consequently, regardless of the sign of $k_{ij}$, we have
\begin{equation}\label{pressure bound}
 (k_{ij})_+\leq\omega_n^{1/n}v_i^{-1/n}.
\end{equation}
Fix $\delta \in (0, v_j)$ and define $v(t):=v+t(e_i-e_j)$ for $t\in[0,\delta]$. Since $\nabla J^S_q=(n-1)\mathbf{k}$, $\frac{\dd}{\dd t}J_q^S(v(t))=(n-1)k_{ij}(v(t))$. Integrating the upper bound in \eqref{pressure bound} and the lower bound obtained by  interchanging $i$ and $j$ gives
\begin{equation}\label{Transfer inequality}
    \left|J^S_q(v+\delta(e_i-e_j))-J^S_q(v)\right|\leq n\omega_n^{1/n}\delta^{(n-1)/n}.
\end{equation}
Any two volume vectors $v,w\in\Delta_q(s_n)$ can be joined by a sequence of $m\leq q-1$ such volume transfers. The amounts transferred $\delta_1,\ldots,\delta_m$ satisfy $\sum_{\ell=1}^m\delta_\ell=\frac12\|v-w\|_1$.  Let $v^{(0)}=v,\ldots,v^{(m)}=w$ be the resulting sequence. By \eqref{Transfer inequality}, the triangle inequality and H\"older's inequality,
\[
\begin{aligned}
\left|J_q^S(v)-J_q^S(w)\right|
&\leq \sum_{\ell=1}^{m}
\left|J_q^S(v^{(\ell)})-J_q^S(v^{(\ell-1)})\right|\\
&\leq n\omega_n^{1/n}\sum_{\ell=1}^{m}\delta_\ell^{(n-1)/n}\\
&\leq n\omega_n^{1/n}m^{1/n}
       \left(\tfrac12\|v-w\|_1\right)^{(n-1)/n},
\end{aligned}
\]
which establishes \eqref{holder continuous}. The estimate gives a unique continuous extension of $J_q^S$ to $\overline{\Delta_q(s_n)}$.

Let $w$ be obtained from $v$ by setting $w_i=0$, $w_j=v_i+v_j$, and $w_\ell=v_\ell$ for every $\ell\notin\{i,j\}$. By the boundary extension property recalled above, $J^S_q(w)=J^S_{q-1}(v^{i\to j}).$ Since $\|v-w\|_1=2v_i$, \eqref{deletion profile} follows from \eqref{holder continuous}.
\end{proof}

\section{Gram concavity and the first-moment inequality}\label{sec:gram}

Fix $v\in\Delta_q(s_n)$, and recall $E=\one^\perp$ from Section~\ref{sec:model}. For a centered site matrix $\mathbf{D}=(d_1, \cdots, d_q)\in\R^{(n+1)\times q}$, which means $\mathbf{D}\one=0$, set
\begin{equation}\label{balanced support}
 \Phi_v(\mathbf{D}):=\inf_{a\in E}\left\{
 \int_{\Sph^n}\max_i(d_i\cdot x+a_i)\,\dd\sigma-a\cdot v\right\},
\end{equation}
where $a=(a_1,\ldots,a_q)^\top\in E$ denotes the vector of offsets. By orthogonal invariance of the spherical measure, we have $\Phi_v(\mathbf U\mathbf{D})=\Phi_v(\mathbf{D})$ for every $\mathbf U\in O(n+1)$. Consequently, $\Phi_v(\mathbf{D})$ depends only on the Gram matrix $\mathbf{D}^\top \mathbf{D}$. Let $\mathcal S_+(E)$ denote the cone of positive semidefinite symmetric bilinear forms on $E$. Since $\dim E=q-1\leq n+1$, every $\mathbf Q\in\mathcal S_+(E)$ can be realized as a Gram matrix $\D^\top\D$ for some centered site matrix $\D$. Therefore, we define
\begin{equation*}
H_v(\mathbf Q):=\Phi_v(\mathbf{D})^2,\qquad \mathrm{where} \,\,\mathbf Q:=\mathbf{D}^\top \mathbf{D}.
\end{equation*}

We first state the following theorem about the Gram concavity and defer its proof to the end of this section.
\begin{theorem}\label{Gram concavity}
Let $n\geq2$, $2\leq q\leq n+2$ and $v\in\Delta_q(s_n)$. Then $H_v$ is continuous, concave and homogeneous of degree one on $\mathcal S_+(E)$, and is $C^2$ on its interior.

Let $\mathbf Q^*:=\mathbf{C}^\top \mathbf{C}$ be the Gram matrix of the standard partition of volumes $v$, with $\mathbf C$ as in \eqref{parametrization}. Then
\[
D^2H_v(\mathbf Q^*)[\mathbf A,\mathbf A]<0
\]
for every symmetric bilinear form $\mathbf A$ on $E$ not proportional to $\mathbf Q^*$. Moreover, for every $\mathbf Q\in\mathcal S_+(E)$,
\[
H_v(\mathbf Q)\leq H_v(\mathbf Q^*)+D H_v(\mathbf Q^*)[\mathbf Q-\mathbf Q^*],
\]
with equality if and only if $\mathbf Q=c\mathbf Q^*$ for some $c\geq0$.
\end{theorem}

\subsection{Balancing and second variations}

We first assume that the sites are affinely independent, which means $\mathbf{D}^\top\mathbf{D}>0$ on $E$.
For $a\in E$, write $f_i(x):=d_i\cdot x+a_i$ for $x\in\R^{n+1}$, and set
\[
\Psi(\mathbf{D},a):=
\int_{\Sph^n}\max_i f_i(x)\,\dd\sigma.
\]
The infimum in \eqref{balanced support} is attained. Indeed, if $a_{\max}=\max_i a_i$, then
\[
 \Psi(\D,a)-a\cdot v\geq
 \sum_i v_i(a_{\max}-a_i)-\sigma(\Sph^n)\max_i|d_i|.
\]
Since $v_i>0$ for all $i$, the right-hand side tends to $+\infty$ as $|a|\to\infty$ with $a\in E$. Combining this with the continuity, we conclude that the infimum is attained. By affine independence of the sites, each pairwise tie set
$\{x\in\Sph^n:f_i(x)=f_j(x)\}$,
$i\neq j$, has zero spherical measure.  Let $a\in E$ be a minimizer of \eqref{balanced support}. Temporarily regard $a$ as an element of $\R^q$ when taking the following partial derivatives. Then
\[
\frac{\partial}{\partial a_i}
\big(\Psi(\D,a)-a\cdot v\big)
=\sigma(P_i\cap\Sph^n)-v_i,
\]
where $P_i:=\{x\in\R^{n+1}:f_i(x)\geq f_j(x) \text{ for all }j\}$.
Since these gradient components sum to zero, minimization on $E$ implies that
\begin{equation}\label{balance condition}
    \sigma(P_i\cap\Sph^n)=v_i\quad \text{for} \,\, i=1,\ldots,q.
\end{equation}

Let $\mathcal U$ denote the set of admissible pairs $(\D,a)$ defined by
\[
\mathcal U:=\left\{(\D,a)\in\R^{(n+1)\times q}\times E:\D\one=0,\ \D^\top \D>0\text{ on }E,\
\sigma(P_i\cap\Sph^n)>0\ \text{for all }i\right\}.
\] 
Fix $(\D,a)\in\mathcal U$ and set $K_i:=P_i\cap\overline{\B^{n+1}}.$ For distinct indices $i,j\in\{1,\ldots,q\}$, set
\[
\begin{aligned}
d_{ij}&:=d_i-d_j,\qquad
a_{ij}:=a_i-a_j,\qquad
e_{ij}:=e_i-e_j,\\
\rho_{ij}&:=\sqrt{1-\frac{a_{ij}^2}{|d_{ij}|^2}},
\qquad
\Sigma_{ij}:=K_i\cap K_j\cap\Sph^n.
\end{aligned}
\]
Here $\Sigma_{ij}$ is the closed interface between cells $i$ and $j$ on $\Sph^n$, agreeing with the corresponding reduced interface up to a $\cH^{n-1}$-null set. By the definition of $P_i$ and the positivity of the cell volumes, there exist $x_i\in P_i\cap\Sph^n$ and $x_j\in P_j\cap\Sph^n$ such that
\[
d_{ij}\cdot x_i+a_{ij}>0,\qquad d_{ij}\cdot x_j+a_{ij}<0.
\]
Since $|x_i|=|x_j|=1$, we obtain
\[
-|d_{ij}|\leq d_{ij}\cdot x_j<-a_{ij}<d_{ij}\cdot x_i\leq |d_{ij}|,
\]
which implies $|a_{ij}|<|d_{ij}|$ and hence $\rho_{ij}>0$.  We call an edge $\{i,j\}$ \emph{active} if $\cH^n(K_i\cap K_j)>0$.

\begin{lemma}\label{Balanced hessian}
The following statements hold:
\begin{itemize}
    \item[(i)] An edge $\{i,j\}$ is active if and only if
$\cH^{n-1}(\Sigma_{ij})>0$. Moreover, the graph of active edges is connected.

    \item[(ii)] $\Psi$ is $C^2$ on $\mathcal U$,
with second variation given by
    \begin{equation}\label{score hessian}
    D_{\mathrm{dist}}^2\Psi[(\dot \D,b),(\dot \D,b)]=\sum_{i<j}\frac1{|d_{ij}|\rho_{ij}}\int_{\Sigma_{ij}}
    \big((\dot d_i-\dot d_j)\cdot x+b_i-b_j\big)^2\,\dd\cH^{n-1},
    \end{equation}
    where $\dot \D:=(\dot d_1, \cdots,\dot d_q)$ and
    $b\in E$ denote variations of $\D$ and $a$, respectively. Here $\dot\D\one=0$.

    \item[(iii)] The minimization problem
    \eqref{balanced support} admits a unique minimizer in $E$. Moreover, $\Phi_v$ is $C^2$ on the open set
    of affinely independent site matrices.
\end{itemize}
\end{lemma}
\begin{proof}
\textbf{Step 1:} We first prove that $\cH^n(K_i\cap K_j)>0$ implies $\cH^{n-1}(\Sigma_{ij})>0$. Fix $(\D,a)\in\mathcal U$. By affine independence of the sites, the linear map $\D^\top:\R^{n+1}\to E$ is surjective. Hence, there exists $x_0\in\R^{n+1}$ such that $\D^\top x_0=-a$.  By affine independence again, for any distinct $i,j,k$, the set $\{f_i=f_j=f_k\}$ has codimension one in the hyperplane $\{f_i=f_j\}$. Since $\mathcal{H}^n(K_i\cap K_j)>0$ for every active edge $e=(i,j)$, we can choose a point \footnote{Here $\operatorname{relint}$
denotes the interior relative to the affine hull.} $x\in\operatorname{relint}(K_i\cap K_j)\cap\B^{n+1}, x\neq x_0,$ such that
\[
f_i(x)=f_j(x)>f_k(x)\quad\text{for all }k\notin\{i,j\}.
\]
Take $\gamma(t):=x_0+t(x-x_0)$ for $t>0$. Since $f_i(x_0)=0$ for all $i$, we have  $f_i(\gamma(t))=tf_i(x).$ Consequently,
\begin{equation}\label{ray inequalities}
f_i(\gamma(t))=f_j(\gamma(t))>f_k(\gamma(t))
\quad\text{for all }t>0,\ k\notin\{i,j\}.
\end{equation}
Since $\gamma(1)=x\in\B^{n+1}$ and $x\neq x_0$, there exists $t_*>1$ such that $|\gamma(t_*)|=1$. By continuity, the strict inequalities in \eqref{ray inequalities} still hold in a neighborhood of $\gamma(t_*)$ in $\{f_i=f_j\}\cap\Sph^n$. Since $|a_{ij}|<|d_{ij}|$, this intersection is an $(n-1)$-dimensional sphere. Hence $\cH^{n-1}(\Sigma_{ij})>0$. Conversely, if $\cH^n(K_i\cap K_j)=0$, the convexity of $K_i\cap K_j$ implies that $\dim\operatorname{aff}(K_i\cap K_j)\leq n-1$. Consequently, $\cH^{n-1}(\Sigma_{ij})=\cH^{n-1}(K_i\cap K_j\cap\Sph^n)=0,$ proving the converse.

To prove the connectedness of the graph of active edges, choose $p_i\in\operatorname{int}(K_i)\cap\B^{n+1}$ for each $i$, avoiding all hyperplanes $\{f_r=f_s\}$, $r\neq s$. For any $i\neq j$, join $p_i$ and $p_j$ by a polygonal path $\gamma:[0,1]\to\B^{n+1}$. By a generic perturbation, we may assume that
\[
\gamma([0,1])\cap\bigcup_{r<s<k}\{f_r=f_s=f_k\}=\emptyset,
\]
and that $\gamma$ intersects each hyperplane $\{f_r=f_s\}$, $r\neq s$, transversely. Let $i=i_0,i_1,\ldots,i_N=j$ be the indices of the successive cells crossed by $\gamma$. Then
\[
\cH^n(K_{i_{\ell-1}}\cap K_{i_\ell})>0 \quad\text{for all }\ell=1,\ldots,N.
\]
Since $i$ and $j$ are arbitrary, the graph of active edges is connected.

\textbf{Step 2:} To compute the Hessian of $\Psi$, we temporarily allow $a\in\R^q$. For $u=(u_1,\ldots,u_q)^\top\in\R^q$, define $m(u):=\max_{1\leq i\leq q}u_i$. Then
\[
\Psi(\D,a)=\int_{\Sph^n}m(\D^\top x+a)\,\dd\sigma.
\]
Since $\nabla m=e_i$ on $\{u_i>u_j:\ j\neq i\}$, the distributional Hessian of $m$ is given by
\begin{equation}\label{Hessian}
D_{\mathrm{dist}}^2m=\frac1{\sqrt2}\sum_{ i<j}e_{ij}e_{ij}^\top\,\cH^{q-1}\!\llcorner
\{u_i=u_j>u_k:\ k\notin\{i,j\}\}.
\end{equation}
For a variation $(\dot \D,b)$ of $(\D,a)$ and any $x\in\Sph^n$, we have
\[
e_{ij}^\top(\dot \D^\top x+b)=(\dot d_i-\dot d_j)\cdot x+b_i-b_j.
\]
Moreover, 
\[
\begin{aligned}
\left|\nabla_{\Sph^n}(f_i-f_j)\right|=\left|d_{ij}-(d_{ij}\cdot x)x\right|=\sqrt{|d_{ij}|^2-a_{ij}^2}=|d_{ij}|\rho_{ij}\quad \mathrm{on } \,\,\Sigma_{ij}.
\end{aligned}
\]
Let $\delta_0$ denote the Dirac delta distribution. Since $|\nabla_u(u_i-u_j)|=\sqrt{2}$, by \eqref{Hessian},
\[
D_{\mathrm{dist}}^2m=\sum_{i<j}e_{ij}e_{ij}^\top \delta_0(u_i-u_j) \chi_{\{u_i>u_k:\ k\notin\{i,j\}\}}.
\]
Set
\[
f_{ij}(x):=f_i(x)-f_j(x),\qquad \dot f_{ij}(x):=(\dot d_i-\dot d_j)\cdot x+b_i-b_j.
\]
By the distributional chain rule and the coarea formula, we obtain
\[
\begin{aligned}
D_{\mathrm{dist}}^2\Psi
[(\dot \D,b),(\dot \D,b)]
&=\sum_{i<j}\int_{\Sph^n}
(\dot f_{ij})^2\delta_0(f_{ij})
\chi_{\{f_i>f_k:\ k\notin\{i,j\}\}}
\,\dd\sigma\\
&=\sum_{i<j}\int_{\Sigma_{ij}}
\frac{(\dot f_{ij})^2}{|\nabla_{\Sph^n}f_{ij}|}
\,\dd\cH^{n-1}\\
&=\sum_{i<j}\frac{1}{|d_{ij}|\rho_{ij}}\int_{\Sigma_{ij}}
\big((\dot d_i-\dot d_j)\cdot x+b_i-b_j\big)^2
\,\dd\cH^{n-1}.
\end{aligned}
\]
Here we used $|\nabla_{\Sph^n}f_{ij}|=|d_{ij}|\rho_{ij}$ on $\Sigma_{ij}$ and the fact that $\cH^{n-1}(\{x\in\Sph^n:f_i(x)=f_j(x)=f_k(x)\})=0$ for any distinct $i,j,k$. This proves \eqref{score hessian} in the distributional sense.

To prove continuity, choose a linear isometry $\mathbf U_{ij}:\R^n\to d_{ij}^\perp$ depending smoothly on $d_{ij}$ locally. Define
\[
X_{ij}(\omega):=-\frac{a_{ij}}{|d_{ij}|^2}d_{ij}+\rho_{ij} \mathbf U_{ij}\omega, \qquad \omega\in\Sph^{n-1}.
\]
Setting $\dot d_{ij}:=\dot d_i-\dot d_j$ and using the change of variables $x=X_{ij}(\omega)$, we obtain
\[
\begin{aligned}
&\frac1{|d_{ij}|\rho_{ij}}\int_{\Sigma_{ij}}
  (\dot d_{ij}\cdot x+b_i-b_j)^2\,\dd\mathcal H^{n-1}(x)\\
  =&\frac{\rho_{ij}^{n-2}}{|d_{ij}|}
\int_{\Sph^{n-1}}
\chi_{\Sigma_{ij}}(X_{ij}(\omega))
\bigl(\dot d_{ij}\cdot X_{ij}(\omega)+b_i-b_j\bigr)^2
\,\dd\mathcal H^{n-1}(\omega).
\end{aligned}
\]
For any $k\notin\{i,j\}$, affine independence implies $\mathbf U_{ij}^\top(d_i-d_k)\neq0$. Hence,
\begin{equation}\label{zero measure}
    \cH^{n-1}\big(\{\omega\in\Sph^{n-1}: f_i(X_{ij}(\omega))=f_k(X_{ij}(\omega))\} \big)=0.
\end{equation}
Let $(\D_m,a_m)\to(\D,a)$ in $\mathcal U$. By \eqref{zero measure}, we have
\[
\chi_{\Sigma_{ij,m}}(X_{ij,m}(\omega)) \to\chi_{\Sigma_{ij}}(X_{ij}(\omega)) \quad\text{a.e. on }\Sph^{n-1}.
\]
Moreover, the integrands are uniformly bounded by $(|\dot d_{ij}|+|b_i-b_j|)^2$. The dominated convergence theorem therefore implies the continuity of the right-hand side of \eqref{score hessian}, including at points where $\cH^{n-1}(\Sigma_{ij})=0$. Consequently, $\Psi$ is $C^2$ on $\mathcal U$.

\textbf{Step 3:} Setting $\dot{\D}=0$ in \eqref{score hessian}, we obtain
\[
\mathbf L:=D_{aa}^2\Psi=\sum_{i<j}\frac{\cH^{n-1}(\Sigma_{ij})}{|d_{ij}|\rho_{ij}}e_{ij}e_{ij}^\top, \qquad b^\top \mathbf L b=\sum_{i<j}\frac{\cH^{n-1}(\Sigma_{ij})}{|d_{ij}|\rho_{ij}}(b_i-b_j)^2.
\]
By the connectedness of the active graph,
\[
b^\top \mathbf L b=0 \quad\Longrightarrow\quad b_1=\cdots=b_q.
\]
Since $E=\one^\perp$, it follows that $\mathbf L|_E$ is positive definite. Suppose that $a_0,a_1\in E$ are two distinct minimizers. Set $b:=a_1-a_0\in E\setminus\{0\}$. By the convexity of $a\mapsto\Psi(\D,a)-a\cdot v$, the function
\[
t\mapsto \Psi(\D,a_0+t(a_1-a_0))-(a_0+t(a_1-a_0))\cdot v
\]
is constant on $[0,1]$. Consequently,
\[
0=\left.\frac{\dd^2}{\dd t^2}\big[\Psi(\D,a_0+tb)-(a_0+tb)\cdot v\big]\right|_{t=0}=b^\top \mathbf L(\D,a_0)b>0,
\]
a contradiction. Hence the minimizer is unique.

Define $G(\D,a):=\nabla_a\Psi(\D,a)-v\in E,$ where $\nabla_a$ denotes the gradient in $\R^q$. The minimizer satisfies $G(\D,a)=0$, and $D_aG(\D,a)|_E=\mathbf L|_E:E\to E$ is invertible. By the implicit function theorem, the unique minimizer $a=a(\D)$ is $C^1$.

Finally, by differentiating $\Phi_v(\D)=\Psi(\D,a(\D))-a(\D)\cdot v$ and using $\nabla_a\Psi(\D,a(\D))=v$, we obtain
\[
\begin{aligned}
D\Phi_v(\D)[\dot \D]
&=D_\D\Psi(\D,a(\D))[\dot \D]+
\big(\nabla_a\Psi(\D,a(\D))-v\big)
\cdot Da(\D)[\dot \D]\\
&=D_\D\Psi(\D,a(\D))[\dot \D].
\end{aligned}
\]
Since $\Psi$ is $C^2$ and $a(\D)$ is $C^1$, we conclude that $\Phi_v$ is $C^2$.
\end{proof}

In the rest of this section, sums over $i<j$ are restricted to active edges, so that
$\cH^{n-1}(\Sigma_{ij})>0$. Let $a=a(\D)$ be the balancing offset from Lemma~\ref{Balanced hessian}(iii), and set
\[
 M_i:=\int_{P_i\cap\Sph^n}x\,\dd\sigma,\qquad  \M:=(M_1,\cdots,M_q).
\]
Applying the divergence theorem to $K_i$, we obtain
\[
\begin{aligned}
 M_i&=\sum_{j\ne i}
 \frac{\cH^n(K_i\cap K_j)}{|d_{ij}|}d_{ij},
 \qquad
 \D\M^\top=\sum_{i<j}
 \frac{\cH^n(K_i\cap K_j)}{|d_{ij}|}
 d_{ij}d_{ij}^\top,\\
 \Phi&:=\Phi_v(\D)=\tr(\D\M^\top)
 =\sum_{i<j}|d_{ij}|\cH^n(K_i\cap K_j)>0.
\end{aligned}
\]
Indeed, the outer unit normals to $K_i$ on $K_i\cap K_j$ and $K_i\cap\Sph^n$ are given almost everywhere by $-d_{ij}/|d_{ij}|$ and $x$, respectively. Moreover, since $\sigma(P_i\cap\Sph^n)=v_i$, we have
\[
\begin{aligned}
\Phi(\D)
&=\sum_{i=1}^q(d_i\cdot M_i+a_iv_i)-a\cdot v=\sum_{i=1}^q d_i\cdot M_i
=\tr(\D^\top\M).
\end{aligned}
\]

Let $W:=\operatorname{span}\{d_1,\ldots,d_q\}$ and let $\mathbf S:W\to W$ be a symmetric operator, extended
by zero on $W^\perp$ when necessary. For sufficiently small $|t|$, define $\D(t):=(\mathbf I_W+2t\mathbf S)^{1/2}\D.$ Then $\D'(0)=\mathbf S\D$, $\D''(0)=-\mathbf S^2\D$, and
\begin{equation}\label{Gram variation}
\D(t)^\top\D(t)=\D^\top\D+2t\D^\top \mathbf S\D.
\end{equation}
Since $\D:E\to W$ is a linear isomorphism, every symmetric operator $\mathbf A:E\to E$ can be uniquely
written as $\mathbf A=2\D^\top \mathbf S\D$ for some symmetric operator $\mathbf S:W\to W$.

Set
\[
 Z:=\sum_{i<j} \frac{\cH^n(K_i\cap K_j)}{|d_{ij}|^3}(d_{ij}\cdot \mathbf S d_{ij})^2
\]
and define
\begin{equation}\label{second energy}
 \mathcal E(\mathbf S):=\min_{b\in E} \sum_{i<j}\frac1{|d_{ij}|\rho_{ij}} \int_{\Sigma_{ij}}(\mathbf S d_{ij}\cdot x+b_i-b_j)^2\,\dd\cH^{n-1}.
\end{equation}

\begin{proposition}
Along the affine Gram variation $\mathbf Q(t)=\mathbf Q+2t\D^\top \mathbf S\D$, we have
\begin{equation}\label{second variation}
\frac{H_v''}{2\Phi}=-\big(\tr(\mathbf S^2\D\M^\top)-Z-\mathcal E(\mathbf S)\big)-\left(Z-\frac{(\tr(\mathbf S\D\M^\top))^2}{\Phi}\right),
\end{equation}
where the derivative is evaluated at $t=0$. Moreover,
\[
 Z-\frac{(\tr(\mathbf S\D\M^\top))^2}{\Phi}\geq0.
\]
\end{proposition}

\begin{proof}
Differentiating the balancing condition $\nabla_a\Psi(\D(t),a(\D(t)))=v$ at $t=0$, we obtain
\[
D^2\Psi[(\mathbf S\D,b_*),(0,b)]=0 \qquad \forall\,b\in E,
\]
where $b_*:=\left.\frac{\dd}{\dd t}a(\D(t))\right|_{t=0}$. Thus, $b_*$ is the minimizer in the definition of $\mathcal E(\mathbf S)$. By the definition of $\Psi$ and Lemma~\ref{Balanced hessian}, we have
\[
D\Phi_v(\D)[\dot{\D}]=\sum_{i=1}^q\dot d_i\cdot M_i =\tr(\dot{\D}\M^\top).
\]
Combining this with \eqref{score hessian}, we obtain
\[
\Phi'=\tr(\mathbf S\D\M^\top),\qquad \Phi''=\mathcal E(\mathbf S)-\tr(\mathbf S^2\D\M^\top).
\]
Since $H_v=\Phi^2$, the identity $H_v''/2\Phi =\Phi''+(\Phi')^2/\Phi$ gives \eqref{second variation}. Moreover,
\begin{equation}\label{Equality 2}
\begin{aligned}
Z-\frac{(\tr(\mathbf S\D\M^\top))^2}{\Phi}=\sum_{i<j}|d_{ij}|\cH^n(K_i\cap K_j) \left( \frac{d_{ij}\cdot \mathbf S d_{ij}}{|d_{ij}|^2} -\frac{\tr(\mathbf S\D\M^\top)}{\Phi}\right)^2\geq0,
\end{aligned}
\end{equation}
which completes the proof.
\end{proof}

Let $\boldsymbol{\Pi}_{ij}$ denote the orthogonal projection onto $d_{ij}^\perp$. Then
\begin{equation}\label{Equality 3}
\begin{aligned}
\tr(\mathbf S^2\D\M^\top)-Z
&=\sum_{i<j}\frac{\cH^n(K_i\cap K_j)}{|d_{ij}|}
\left(|\mathbf S d_{ij}|^2-
\frac{(d_{ij}\cdot \mathbf S d_{ij})^2}{|d_{ij}|^2}\right)\\
&=\sum_{i<j}\frac{\cH^n(K_i\cap K_j)}{|d_{ij}|}
|\boldsymbol{\Pi}_{ij}\mathbf S d_{ij}|^2.
\end{aligned}
\end{equation}
By \eqref{second variation}, \eqref{Equality 2} and \eqref{Equality 3},  to establish the concavity of $H_v$, it suffices to prove that
\begin{equation}\label{key inequality}
 \mathcal E(\mathbf S)\leq\sum_{i<j}\frac{\cH^n(K_i\cap K_j)}{|d_{ij}|}|\boldsymbol{\Pi}_{ij}\mathbf S d_{ij}|^2.
\end{equation}
The estimate \eqref{key inequality} holds for every $(\D,a)\in\mathcal U$, with $\mathcal E$ defined by \eqref{second energy}, without assuming the balancing condition \eqref{balance condition}.

We first reformulate \eqref{key inequality} as an inequality on the \emph{cycle space} of the graph of active edges.
For each active edge $\{i,j\}$, define
\begin{equation}\label{def of uca}
\begin{aligned}
\mu_{ij}:=\frac{\int_{\Sigma_{ij}}x\,\dd\cH^{n-1}}{\cH^{n-1}(\Sigma_{ij})}, \quad \boldsymbol{\mathsf C}_{ij}:=\frac{\int_{\Sigma_{ij}} (x-\mu_{ij})(x-\mu_{ij})^\top\,\dd\cH^{n-1}}{\cH^{n-1}(\Sigma_{ij})},\quad
A_{ij} :=\frac{\cH^{n-1}(\Sigma_{ij})}{|d_{ij}|\rho_{ij}}.
\end{aligned}
\end{equation}
Choosing $i<j$ for each active edge, we define the incidence operator $\partial_1$ on real edge-indexed vectors by
\begin{equation}\label{def of partial}
\partial_1\mathbf j:=\sum_{i<j}j_{ij}e_{ij}, \qquad \mathbf j=(j_{ij})_{i<j}.
\end{equation}
The cycle space of the graph is $\ker\partial_1$. By the definitions of $\mu_{ij}$ and $\boldsymbol{\mathsf C}_{ij}$, we have
\begin{equation}\label{reduce of E}
\mathcal E(\mathbf S)=\sum_{i<j}A_{ij}(\mathbf S d_{ij})^\top\boldsymbol{\mathsf C}_{ij}(\mathbf S d_{ij})
+\min_{b\in E}\sum_{i<j}A_{ij}(\mathbf S d_{ij}\cdot\mu_{ij}+b_i-b_j)^2.
\end{equation}
Using the duality identity
\begin{equation}\label{duality}
    A_{ij}y^2=\sup_{\xi\in\R}\left(2\xi y-\xi^2/A_{ij}\right),
\end{equation}
we obtain
\begin{equation}\label{equality with sup}
    \mathcal E(\mathbf S)=\sum_{i<j}A_{ij}(\mathbf S d_{ij})^\top\boldsymbol{\mathsf C}_{ij}(\mathbf S d_{ij})
+\sup_{\mathbf j\in\ker\partial_1}\left(2\mathbf j\cdot \mathbf g-\sum_{i<j}\frac{j_{ij}^2}{A_{ij}}\right),
\end{equation}
where $\mathbf g:=(\mathbf S d_{ij}\cdot\mu_{ij})_{i<j}$. Indeed, for any $\mathbf j\in\ker\partial_1$ and $b\in E$, $\sum_{i<j}j_{ij}(b_i-b_j)=b\cdot\partial_1 \mathbf j=0.$ Moreover, if $\bar b$ minimizes the offset term in \eqref{reduce of E}, the supremum in \eqref{equality with sup} is attained at $\mathbf j=(j_{ij})_{i<j}$ with $ j_{ij}=A_{ij}(\mathbf S d_{ij}\cdot\mu_{ij}+\bar b_i-\bar b_j),$ since the first-order optimality condition for $\bar b$ gives $\beta\cdot\partial_1\mathbf j=0$ for all $\beta\in E$, and hence $\partial_1\mathbf j=0$.

Set
\begin{equation}\label{def of KS}
\mathcal K(\mathbf S):=\sum_{i<j}\frac{\cH^n(K_i\cap K_j)}{|d_{ij}|}|\boldsymbol{\Pi}_{ij}\mathbf S d_{ij}|^2
-\sum_{i<j}A_{ij}(\mathbf S d_{ij})^\top\boldsymbol{\mathsf C}_{ij}(\mathbf S d_{ij}).
\end{equation}
Thus, \eqref{key inequality} is equivalent to
\begin{equation}\label{cycle target}
 \mathcal K(\mathbf S)\geq 2\mathbf{j}\cdot \mathbf{g}-\sum_{i<j}\frac{j_{ij}^2}{A_{ij}}\qquad \forall\,\mathbf{j}\in\ker\partial_1.
\end{equation}
In the following two subsections, we establish \eqref{cycle target} for generic offsets in the sense of \eqref{generic condition}. The validity of \eqref{key inequality} for arbitrary admissible offsets then follows by continuity.

\subsection{Second variation of the face functional}
For each $I\subseteq\{1,\ldots,q\}$ with $|I|\geq2$, fix $i_0\in I$ and define
\begin{equation}\label{def of LI}
    L_I:=\big\{x\in\R^{n+1}:f_i(x)=f_{i_0}(x),\text{ for all } i\in I\setminus\{i_0\}\big\}.
\end{equation}
By affine independence, $\dim L_I=n+2-|I|$. Throughout this and the next subsection, until the continuity argument in the proof of Theorem~\ref{Gram concavity}, we assume that the offsets are \emph{generic}, namely,
\begin{equation}\label{generic condition}
\operatorname{dist}(0,L_I)\neq1 \qquad\text{for all }I\text{ with }|I|\geq2.
\end{equation}

We call a nonempty subset $I$ active if $\cH^{n+2-|I|} (\bigcap_{i\in I}K_i)>0.$ Let $N$ be the \emph{nerve}  of $(K_i)_{i=1}^q$, namely the simplicial complex on $\{1,\ldots,q\}$ defined by
\begin{equation}\label{def of nerve}
I\in N \quad\Longleftrightarrow\quad \bigcap_{i\in I}K_i\neq\varnothing \qquad \text{for }\varnothing\neq I\subset\{1,\ldots,q\}.
\end{equation}
For $k\geq0$, let $C_k(N;\R)$ denote the space of \emph{oriented simplicial $k$-chains} with real coefficients,
and let
\[
\partial_k:C_k(N;\R)\to C_{k-1}(N;\R), \qquad k\geq1,
\]
denote the \emph{simplicial boundary operator}. For each edge $\{i,j\}$ with $i<j$, we choose the orientation from $j$ to $i$, so that $\partial_1$ agrees with \eqref{def of partial}.
\begin{lemma}\label{Ball nerve}
The nerve $N$ is contractible. If the offsets are generic, the nonempty simplices of $N$ are precisely the active subsets. In particular,
\begin{equation}\label{cycle filling}
 \ker\partial_1=\operatorname{im}\partial_2.
\end{equation}
\end{lemma}
\begin{proof}
For $\varepsilon>0$ and $i\in\{1,\ldots,q\}$, set $U_i^\varepsilon:=K_i+\B^{n+1}_\varepsilon$. Then each $U_i^\varepsilon$ is open and convex, and
\[
\bigcup_{i=1}^q U_i^\varepsilon=\left(\bigcup_{i=1}^q K_i\right)+\B^{n+1}_\varepsilon=\B^{n+1}_{1+\varepsilon}.
\]
We claim that, for sufficiently small $\varepsilon>0$, $\bigcap_{i\in I}K_i=\varnothing$ implies $\bigcap_{i\in I}U_i^\varepsilon=\varnothing.$ Assume, by contradiction, that $\bigcap_{i\in I}K_i=\varnothing$ but there exist $\varepsilon_\ell\downarrow0$ and $x_\ell\in\bigcap_{i\in I}U_i^{\varepsilon_\ell}.$ Since $(x_\ell)_{\ell\geq 1}$ is bounded, up to a subsequence, we may assume that $x_\ell\to x\in\R^{n+1}$. Since $\operatorname{dist}(x_\ell,K_i)<\varepsilon_\ell$ for all $i\in I$, we obtain $x\in\bigcap_{i\in I}K_i,$ a contradiction. Since $K_i\subset U_i^\varepsilon$ for all $i$, we obtain
\[
\bigcap_{i\in I}K_i\neq\varnothing \quad\Longleftrightarrow\quad \bigcap_{i\in I}U_i^\varepsilon\neq\varnothing
\]
for all nonempty subsets $I$ and sufficiently small $\varepsilon>0$. Hence the nerve of $(U_i^\varepsilon)_{i=1}^q$ coincides with $N$. By the nerve theorem \cite[Corollary 4G.3]{Hatcher}, $N$ is homotopy equivalent to $\B^{n+1}_{1+\varepsilon}$ and hence is contractible.

We next show that every nonempty simplex of $N$ is active under the assumption \eqref{generic condition}. The singleton case follows from positive cell volumes, so it remains to consider $|I|\geq2$. Suppose first that $x\in\bigcap_{i\in I}K_i\cap\B^{n+1}.$ By the surjectivity of $\D^\top:\R^{n+1}\to E$, there exists $w\in\R^{n+1}$ such that
\[
d_{ij}\cdot w=0 \quad \text{for }i,j\in I, \qquad \text{and} \qquad  d_{ik}\cdot w=1 \quad \text{for }i\in I,\ k\notin I.
\]
For sufficiently small $t>0$, we have $x+tw\in L_I\cap\B^{n+1}$ and
\[
f_{ik}(x+tw)=f_{ik}(x)+t>0 \quad \text{for }i\in I,\ k\notin I.
\]
Thus, $\bigcap_{i\in I}K_i$ contains a relatively open subset of $L_I$. Since $\dim L_I=n+2-|I|$, we have shown that
\begin{equation}\label{active intersection}
\bigcap_{i\in I}K_i\cap\B^{n+1}\neq\varnothing \quad\Longrightarrow\quad \cH^{n+2-|I|}\left(\bigcap_{i\in I}K_i\right)>0.
\end{equation}

It remains to exclude the case
\[
\varnothing\ne\bigcap_{i\in I}K_i\subset\Sph^n, \qquad |I|\geq2.
\]
Choose $x\in\bigcap_{i\in I}K_i$ and set $J:=\{j:f_j(x)=\max_k f_k(x)\}\supseteq I.$ By continuity, there exists a relative neighborhood
$U$ of $x$ in $L_J$ such that
\[
f_j(y)>f_k(y) \qquad j\in J,\ k\notin J,\ y\in U.
\]
Consequently, $U\cap\B^{n+1}\subseteq\bigcap_{i\in I}K_i \cap\B^{n+1}=\varnothing.$ Hence $x$ is a local minimizer of the Euclidean norm on the affine space $L_J$, and therefore a global minimizer, which implies $\operatorname{dist}(0,L_J)=|x|=1,$ contradicting \eqref{generic condition}. Consequently, every nonempty intersection $\bigcap_{i\in I}K_i$ meets $\B^{n+1}$ and is therefore active by \eqref{active intersection}. Hence the nonempty simplices of $N$ are precisely the active subsets.

Finally, since $N$ is contractible, its first homology group with real coefficients vanishes, i.e.,
\[
H_1(N;\R)=\frac{\ker\partial_1}{\operatorname{im}\partial_2}=0,
\]
which proves \eqref{cycle filling}.
\end{proof}

For active subsets $\Gamma,\vartheta\subset\{1,\ldots,q\}$ with $|\Gamma|=3$ and $|\vartheta|=4$, respectively, set
\begin{equation}\label{some notations}
 q_\Gamma:=\cH^{n-1}(\bigcap_{i\in\Gamma}K_i),\quad c_\Gamma:=\frac1{q_\Gamma}\int_{\bigcap_{i\in\Gamma}K_i}x\,\dd\cH^{n-1},\quad
 I_\vartheta:=\int_{\bigcap_{i\in\vartheta}K_i} (1-|x|^2)\,\dd\cH^{n-2}.
\end{equation}
When $n=2$, the measure $\cH^{n-2}=\cH^0$ is understood as counting measure. Fix an active edge $\{i,j\}$. We parameterize the hyperplane $L_{\{i,j\}}$ by
\[
x=-\frac{a_{ij}}{|d_{ij}|^2}d_{ij}+y, \qquad y\in d_{ij}^\perp.
\]
For each $k\notin\{i,j\}$, let $\Gamma=\{i,j,k\}$. Then the condition $f_i(x)\geq f_k(x)$ is equivalent to $\eta_{ij,\Gamma}\cdot y\leq h_{ij,\Gamma},$ where
\begin{equation}\label{def pf eta and h}
\eta_{ij,\Gamma}:=\frac{\boldsymbol{\Pi}_{ij}d_{ki}}{|\boldsymbol{\Pi}_{ij}d_{ki}|},\qquad
h_{ij,\Gamma}:=\frac{a_{ik}+\frac{a_{ij}}{|d_{ij}|^2}d_{ki}\cdot d_{ij}}{|\boldsymbol{\Pi}_{ij}d_{ki}|}.
\end{equation}
Note that these quantities are unchanged when $i$ and $j$ are interchanged. By Lemma~\ref{Ball nerve}, if $\Gamma$ is not active, then $K_i\cap K_j\cap K_k=\varnothing.$ Hence, the hyperplane $\{f_i=f_k\}$ does not meet $K_i\cap K_j$. By compactness, the corresponding inequality is strict on $K_i\cap K_j$. These constraints may be removed when intersecting with the ball near the reference parameters. Indeed, if a point satisfying the retained constraints in the ball violated a deleted constraint, the segment from a point of $K_i\cap K_j$ to it would first leave the original feasible set through a deleted bounding hyperplane, contradicting strictness there. This remains true under sufficiently small perturbations of the ball and the retained face offsets, by compactness.

Keeping $\eta_{ij,\Gamma}$ fixed, we introduce a real parameter $h_\Gamma$ for each active triple $\Gamma\supset\{i,j\}$ and set $h=(h_\Gamma)_\Gamma$. Define
\begin{equation}\label{def of Pij}
P_{ij}(h):=\big\{y\in d_{ij}^\perp: \eta_{ij,\Gamma}\cdot y\leq h_\Gamma \text{ for all active }\Gamma\supset\{i,j\}\big\}.
\end{equation}
Writing $h_{ij}:=(h_{ij,\Gamma})_\Gamma$, we have
\[
K_i\cap K_j=-\frac{a_{ij}}{|d_{ij}|^2}d_{ij}+\left(P_{ij}(h_{ij})\cap\{y\in d_{ij}^\perp:|y|\leq\rho_{ij}\}\right),
\]
where $\rho_{ij}=\sqrt{1-\frac{a_{ij}^2}{|d_{ij}|^2}}$. For $R>0$ and $z\in d_{ij}^\perp$, define
\begin{equation*}
\mathcal F_{ij}(R,z,h):=\int_{P_{ij}(h)}(R^2-|y+z|^2)_+\,\dd y.
\end{equation*}
We will study $\mathcal F_{ij}$ near $(R,z,h)=(\rho_{ij},0,h_{ij})$. For convenience, write $\mathcal F:=\mathcal F_{ij}$ and set $s:=R^2$, using the same symbol $\mathcal F$ for the function $(s,z,h)\mapsto\mathcal F(\sqrt{s},z,h)$. Whenever $\mathcal F_{ss}\neq0$, we define the \emph{Schur complement} of $\mathcal F_{ss}$ in the Hessian of $\mathcal F$ by
\[
\boldsymbol{\mathbf T}:=
\begin{pmatrix}
\boldsymbol{\mathbf T}_{zz}&\boldsymbol{\mathbf T}_{zh}\\
\boldsymbol{\mathbf T}_{hz}&\boldsymbol{\mathbf T}_{hh}
\end{pmatrix}
=
\begin{pmatrix}
\mathcal F_{zz}&\mathcal F_{zh}\\
\mathcal F_{hz}&\mathcal F_{hh}
\end{pmatrix}
-\frac{1}{\mathcal F_{ss}}
\begin{pmatrix}
\mathcal F_{zs}\\
\mathcal F_{hs}
\end{pmatrix}
\begin{pmatrix}
\mathcal F_{sz}&\mathcal F_{sh}
\end{pmatrix}.
\]

\begin{lemma}
Fix an active edge $\{i,j\}$. The following statements hold:
\begin{enumerate}
\item[(i)] The function $\mathcal F^{1/(n+2)}$ is jointly concave in $(R,z,h)$ on the domain $\{(R,z,h):R>0,\ \mathcal F(R,z,h)>0\}.$

\item[(ii)] Regarding $\mathcal F$ as a function of $(s,z,h)$, its Hessian at $(\rho_{ij}^2,0,h_{ij})$ has at most one positive eigenvalue. Moreover,
\[
\mathcal F_{ss}=\frac{\cH^{n-1}(\Sigma_{ij})}{2\rho_{ij}}>0.
\]
Consequently, $\boldsymbol{\mathbf T}$ is negative semidefinite.

\item[(iii)] Define the operator $\widehat{\mathbf K}_{ij}$ on
$d_{ij}^\perp$ by
\begin{equation}\label{def of hatK}
\widehat{\mathbf K}_{ij}:=\rho_{ij}\cH^n(K_i\cap K_j)\mathbf I_{d_{ij}^\perp}-\int_{\Sigma_{ij}}(x-\mu_{ij})(x-\mu_{ij})^\top\,\dd\cH^{n-1}.
\end{equation}
At $(s,z,h)=(\rho_{ij}^2,0,h_{ij})$, we have
\begin{equation}\label{face schur blocks}
\begin{aligned}
\boldsymbol{\mathbf T}_{zz}=-\frac{2}{\rho_{ij}}\widehat{\mathbf K}_{ij}, \qquad
\boldsymbol{\mathbf T}_{zh_\Gamma}=2q_\Gamma(\mu_{ij}-c_\Gamma),\qquad
\boldsymbol{\mathbf T}_{hh}=\mathcal F_{hh}-\frac{2\rho_{ij}}{\cH^{n-1}(\Sigma_{ij})} \mathbf q\mathbf q^\top,
\end{aligned}
\end{equation}
where $\mathbf q=(q_\Gamma)_\Gamma$ is indexed by the active triples $\Gamma\supset\{i,j\}$.
\end{enumerate}
\end{lemma}

\begin{proof}
To prove (i), consider the auxiliary convex set
\[
K(R,z,h):=\big\{(y,u)\in P_{ij}(h)\times\R^2: |y+z|^2+|u|^2\leq R^2\big\}.
\]
By Fubini's theorem, $\cH^{n+2}(K(R,z,h))=\pi\mathcal F(R,z,h).$ For $t\in[0,1]$, set
\[
(R_t,z_t,h_t):=(1-t)(R_0,z_0,h_0)+t(R_1,z_1,h_1),
\qquad K_t:=K(R_t,z_t,h_t).
\]
Given $(y_0,u_0)\in K_0$ and $(y_1,u_1)\in K_1$, let $(y_t,u_t):=(1-t)(y_0,u_0)+t(y_1,u_1).$ By the definition of $P_{ij}(h)$, we have $y_t\in P_{ij}(h_t)$. Moreover, the triangle inequality gives
\[
|(y_t+z_t,u_t)|\leq(1-t)|(y_0+z_0,u_0)|+t|(y_1+z_1,u_1)|\leq R_t.
\]
Thus, $(1-t)K_0+tK_1\subseteq K_t$. By the Brunn--Minkowski inequality \cite[Theorem~4.1]{Gardner},
\[
\begin{aligned}
\mathcal F(R_t,z_t,h_t)^{1/(n+2)}\geq (1-t)\mathcal F(R_0,z_0,h_0)^{1/(n+2)}+t\mathcal F(R_1,z_1,h_1)^{1/(n+2)},
\end{aligned}
\]
which proves the joint concavity of $\mathcal F^{1/(n+2)}$. The domain $\{R>0,\ \mathcal F>0\}$ is convex by the above inequality and open by continuity of $\mathcal F$.

To prove (ii), by the concavity of $\mathcal F^{1/(n+2)}$, we have
\[
0\ \geq\ D^2(\mathcal F^{\frac1{n+2}})=\frac{\mathcal F^{-\frac{n+1}{n+2}}}{n+2} \left(
D^2\mathcal F-\frac{n+1}{(n+2)\mathcal F}\nabla\mathcal F\otimes\nabla\mathcal F\right)
\]
at points of twice differentiability. Hence,
\[
D^2\mathcal F \leq\frac{n+1}{(n+2)\mathcal F}\nabla\mathcal F\otimes\nabla\mathcal F.
\]
Since the right-hand side is positive semidefinite and has rank at most one, $D^2\mathcal F$ has at most one positive eigenvalue. 

We now verify that $\mathcal F$ is $C^2$ in a neighborhood of $(R,z,h)=(\rho_{ij},0,h_{ij})$. By affine independence of the sites, the vectors $\boldsymbol{\Pi}_{ij}d_{ki}$ corresponding to the active triples $\Gamma=\{i,j,k\}$ are linearly independent. Moreover, by \eqref{generic condition}, at $(R,z,h)=(\rho_{ij},0,h_{ij})$, every intersection of the cutting hyperplanes $\{\eta_{ij,\Gamma}\cdot y=h_\Gamma\}$ is either disjoint from the sphere $\{|y+z|=R\}$ or meets it transversely. The linear independence and transversality conditions persist under small perturbations of $(R,z,h)$. Using local coordinates adapted to the cutting hyperplanes and the spherical boundary, together with a partition of unity, we obtain the desired $C^2$ regularity of $\mathcal F$.

Under the change of variables $R=\sqrt{s}$, the chain rule gives
\[
\begin{aligned}
D^2_{(s,z,h)}\mathcal F =\mathbf J^\top D^2_{(R,z,h)}\mathcal F\mathbf J -\frac{\mathcal F_R}{4R^3}e_se_s^\top,\qquad \mathbf J:=\operatorname{diag}((2R)^{-1},\mathbf I, \mathbf I),
\end{aligned}
\]
where $e_s$ is the unit vector in the $s$-direction. Since
\[
\mathcal F_R =2R\cH^n\big(P_{ij}(h)\cap\{y:|y+z|<R\}\big)>0,
\]
the Hessian $D^2_{(s,z,h)}\mathcal F$ also has at most one positive eigenvalue. At $(s,z,h)=(\rho_{ij}^2,0,h_{ij})$, the coarea formula gives $\mathcal F_{ss}=\cH^{n-1}(\Sigma_{ij})/(2\rho_{ij})>0.$ Since $\mathcal F_{ss}>0$, Haynsworth's inertia additivity formula \cite{Haynsworth} implies that $\boldsymbol{\mathbf T}$ is negative semidefinite, which proves (ii).

To prove (iii), write $y=x+\frac{a_{ij}}{|d_{ij}|^2}d_{ij}$. Differentiating $\mathcal F$ with respect to $s$ and $z$ and applying the coarea formula, we obtain
\[
\begin{aligned}
\mathcal F_{sz} =-\frac{1}{\rho_{ij}} \int_{\Sigma_{ij}}y\,\dd\cH^{n-1},\qquad \mathcal F_{zz}=-2\cH^n(K_i\cap K_j)\mathbf I_{d_{ij}^\perp} +\frac{2}{\rho_{ij}} \int_{\Sigma_{ij}}yy^\top\,\dd\cH^{n-1}.
\end{aligned}
\]
Similarly, differentiating with respect to $h_\Gamma$ gives
\[
\mathcal F_{sh_\Gamma}=q_\Gamma,\qquad \mathcal F_{zh_\Gamma}=-2q_\Gamma\left(c_\Gamma+ \frac{a_{ij}}{|d_{ij}|^2}d_{ij}\right).
\]
Here all derivatives are evaluated at $(s,z,h)=(\rho_{ij}^2,0,h_{ij})$. Substituting these identities into the definition of $\boldsymbol{\mathbf T}$ yields \eqref{face schur blocks}. This completes the proof.
\end{proof}

Let $\mathbf S$ be the symmetric operator in \eqref{Gram variation} and set $p_{ij}:=\boldsymbol{\Pi}_{ij}\mathbf S d_{ij}$. Let $t_{ij}=(t_{ij,\Gamma})_\Gamma$ be an arbitrary real vector indexed by the active triples $\Gamma\supset\{i,j\}$. Since $\boldsymbol{\mathbf T}$ is negative semidefinite, we have $\begin{pmatrix}p_{ij}\\ t_{ij}\end{pmatrix}^{\!\top} \boldsymbol{\mathbf T} \begin{pmatrix}p_{ij}\\ t_{ij}\end{pmatrix}\leq0.$ Substituting \eqref{face schur blocks} and dividing
by $2|d_{ij}|$, we obtain
\begin{equation}\label{face-test}
\begin{aligned}
\frac{p_{ij}^\top\widehat{\mathbf K}_{ij}p_{ij}}{|d_{ij}|\rho_{ij}}\geq{}&\frac{2}{|d_{ij}|}
\sum_{\Gamma\supset\{i,j\}}
q_\Gamma t_{ij,\Gamma}p_{ij}\cdot(\mu_{ij}-c_\Gamma)\\
&+\frac{1}{2|d_{ij}|}t_{ij}^\top(\mathcal F_{ij})_{hh}t_{ij}-\frac{\rho_{ij}}{|d_{ij}|\cH^{n-1}(\Sigma_{ij})}
\left(\sum_{\Gamma\supset\{i,j\}}q_\Gamma t_{ij,\Gamma}\right)^2.
\end{aligned}
\end{equation}
By the definitions of $\widehat{\mathbf K}_{ij}$ in \eqref{def of hatK} and $\mathcal K(\mathbf S)$ in \eqref{def of KS}, we obtain
\[
\sum_{i<j} \frac{p_{ij}^\top\widehat{\mathbf K}_{ij}p_{ij}}{|d_{ij}|\rho_{ij}}=\mathcal K(\mathbf S).
\]

\begin{lemma}\label{lem:hessian of F}
Fix an active edge $\{i,j\}$. For distinct active triples $\Gamma,\Gamma'\supset\{i,j\}$, let $\theta_{\Gamma\Gamma'} :=\arccos(\eta_{ij,\Gamma}\cdot\eta_{ij,\Gamma'})\in(0,\pi).$ At $(s,z,h)=(\rho_{ij}^2,0,h_{ij})$, the entries of $\mathcal F_{hh}$ are given by
\begin{equation}\label{entries of F}
\begin{aligned}
(\mathcal F_{hh})_{\Gamma\Gamma'}
&=
\begin{cases}
\dfrac{I_{\Gamma\cup\Gamma'}}{\sin\theta_{\Gamma\Gamma'}},
& \Gamma\cup\Gamma'\in N,\\[4pt]
0,& \Gamma\cup\Gamma'\notin N,
\end{cases}
\qquad \Gamma\ne\Gamma',\\[4pt]
(\mathcal F_{hh})_{\Gamma\Gamma}
&=-2h_{ij,\Gamma}q_\Gamma
-\sum_{\substack{\Gamma'\ne\Gamma\\
                 \Gamma\cup\Gamma'\in N}}
I_{\Gamma\cup\Gamma'}\cot\theta_{\Gamma\Gamma'}.
\end{aligned}
\end{equation}
Here $q_\Gamma$, $I_{\Gamma\cup\Gamma'}$ and the nerve $N$ are defined in \eqref{some notations} and \eqref{def of nerve}, respectively.  
\end{lemma}
\begin{proof}
Fix $R=\rho_{ij}$ and $z=0$. Differentiating $\mathcal F$ with respect to $h_\Gamma$, we obtain
\[
\mathcal F_{h_\Gamma} =\int_{P_{ij}(h)\cap\{\eta_{ij,\Gamma}\cdot y=h_\Gamma\}} (\rho_{ij}^2-|y|^2)_+\,\dd\cH^{n-1}.
\]
Writing $y=h_\Gamma\eta_{ij,\Gamma}+w$ with $w\perp\eta_{ij,\Gamma}$, we have $|y|^2=h_\Gamma^2+|w|^2$. For any other active triple $\Gamma'\neq\Gamma$, the inequality $\eta_{ij,\Gamma'}\cdot y\leq h_{\Gamma'}$ in \eqref{def of Pij} becomes
\[
\frac{\eta_{ij,\Gamma'}-\cos\theta\,\eta_{ij,\Gamma}}{\sin\theta}\cdot w
\leq\frac{h_{\Gamma'}-h_\Gamma\cos\theta}{\sin\theta},\qquad \theta:=\theta_{\Gamma\Gamma'}.
\]
Since the vector on the left-hand side is a unit vector, differentiating $\mathcal F_{h_\Gamma}$ with respect to $h_{\Gamma'}$ and applying the coarea formula on the hyperplane $\{\eta_{ij,\Gamma}\cdot y=h_\Gamma\}$, we obtain
\[
(\mathcal F_{hh})_{\Gamma\Gamma'}=\frac{1}{\sin\theta}\int_{\substack{y\in P_{ij}(h)\\\eta_{ij,\Gamma}\cdot y=h_\Gamma\\\eta_{ij,\Gamma'}\cdot y=h_{\Gamma'}}}(\rho_{ij}^2-|y|^2)_+\,\dd\cH^{n-2}.
\]
At $h=h_{ij}$, the translation $x=-\frac{a_{ij}}{|d_{ij}|^2}d_{ij}+y$ maps the integration domain restricted to $|y|\leq\rho_{ij}$
onto $\bigcap_{k\in\Gamma\cup\Gamma'}K_k$.
Since $\rho_{ij}^2-|y|^2=1-|x|^2$, by
\eqref{some notations}, we obtain
\[
(\mathcal F_{hh})_{\Gamma\Gamma'}=
\begin{cases}
\dfrac{I_{\Gamma\cup\Gamma'}}{\sin\theta},
&\Gamma\cup\Gamma'\in N,\\[4pt]
0,&\Gamma\cup\Gamma'\notin N.
\end{cases}
\]

For the diagonal entry, we instead differentiate $\mathcal F_{h_\Gamma}$ with respect to $h_\Gamma$. Using the same parametrization $y=h_\Gamma\eta_{ij,\Gamma}+w$, the derivative of the weight $(\rho_{ij}^2-h_\Gamma^2-|w|^2)_+$ contributes $-2h_{ij,\Gamma}q_\Gamma$ at $h=h_{ij}$. Moreover, since
\[
\frac{\partial}{\partial h_\Gamma} \left(\frac{h_{\Gamma'}-h_\Gamma\cos\theta}{\sin\theta}\right)=-\cos\theta\,\frac{\partial}{\partial h_{\Gamma'}}\left(\frac{h_{\Gamma'}-h_\Gamma\cos\theta}{\sin\theta}\right),
\]
we obtain
\[
\begin{aligned}
(\mathcal F_{hh})_{\Gamma\Gamma}=-2h_{ij,\Gamma}q_\Gamma-\sum_{\Gamma'\neq\Gamma}\cos\theta
(\mathcal F_{hh})_{\Gamma\Gamma'}=-2h_{ij,\Gamma}q_\Gamma-\sum_{\substack{\Gamma'\neq\Gamma\\\Gamma\cup\Gamma'\in N}}I_{\Gamma\cup\Gamma'}\cot\theta.
\end{aligned}
\]
There are no additional contributions from the spherical boundary, since the weight vanishes there. This proves \eqref{entries of F}.
\end{proof}

\subsection{The cycle inequality}
Choose an orientation for each simplex of the nerve $N$. For each edge $\{i,j\}$ with $i<j$, let $[j,i]$ denote the oriented edge from $j$ to $i$, so that $\partial_1[j,i]=e_{ij}$. We write
\[
\partial_2\Gamma=\sum_{\substack{i<j\\\{i,j\}\subset\Gamma}}\varepsilon_{ij,\Gamma}[j,i],
\qquad\partial_3\vartheta=\sum_{\substack{\Gamma\subset\vartheta\\|\Gamma|=3}}\varepsilon_{\Gamma,\vartheta}\Gamma,
\]
where $\varepsilon_{ij,\Gamma},\varepsilon_{\Gamma,\vartheta}\in\{-1,1\}$ are the corresponding incidence signs. Recall that $\partial_1\partial_2=0$ and $\partial_2\partial_3=0$.

Let $\Gamma,\Gamma'$ be two distinct triangular faces of an active tetrahedron $\vartheta$, with $\Gamma\cap\Gamma'=\{i,j\}$. By the definition of $\eta_{ij,\Gamma}$ in \eqref{def pf eta and h}, the angle $\theta_{\Gamma\Gamma'}$ in Lemma~\ref{lem:hessian of F} is precisely the interior dihedral angle between the faces $\Gamma$ and $\Gamma'$ along their common edge $\{i,j\}$. For the corresponding site simplices, define
\[
\Delta_\Gamma:=\cH^2\bigl(\operatorname{conv}\{d_i:i\in\Gamma\}\bigr),\qquad W_\vartheta:=\cH^3\bigl(\operatorname{conv}\{d_i:i\in\vartheta\}\bigr),
\]
where $\operatorname{conv}$ denotes the convex hull. We claim that
\begin{equation}\label{tetrahedron geometry}
\begin{aligned}
\frac{|d_{ij}|}{\sin\theta_{\Gamma\Gamma'}}=\frac{2\Delta_\Gamma\Delta_{\Gamma'}}{3W_\vartheta},\qquad
\sum_{\substack{\Gamma'\subset\vartheta,\ |\Gamma'|=3\\  \Gamma'\neq\Gamma}}|d_{ij}|\cot\theta_{\Gamma\Gamma'}
&=\frac{2\Delta_\Gamma^2}{3W_\vartheta},
\end{aligned}
\end{equation}
where, in each summand, $\{i,j\}=\Gamma\cap\Gamma'$. Indeed, writing $\Gamma=\{i,j,k\}$ and $\Gamma'=\{i,j,\ell\}$, we have
\[
\Delta_\Gamma=\frac12|d_{ij}|\,|\boldsymbol{\Pi}_{ij}d_{ki}|,\qquad
\Delta_{\Gamma'}=\frac12|d_{ij}|\,|\boldsymbol{\Pi}_{ij}d_{\ell i}|,
\]
and
\[
W_\vartheta=\frac16|d_{ij}|\,|\boldsymbol{\Pi}_{ij}d_{ki}|\,|\boldsymbol{\Pi}_{ij}d_{\ell i}|\sin\theta_{\Gamma\Gamma'},
\]
which gives the first identity in \eqref{tetrahedron geometry}.

For the second identity, let $\nu_\Gamma$ denote the outward unit normal to the triangular face $\Gamma$
in the affine span of the site tetrahedron. By the divergence theorem,  $\sum_{\substack{\Gamma'\subset\vartheta\\|\Gamma'|=3}} \Delta_{\Gamma'}\nu_{\Gamma'}=0.$ Taking the inner product with $\nu_\Gamma$ and using $\nu_\Gamma\cdot\nu_{\Gamma'}=-\cos\theta_{\Gamma\Gamma'}$ for $\Gamma'\neq\Gamma$, we obtain
\[
\Delta_\Gamma=\sum_{\substack{\Gamma'\subset\vartheta,\ |\Gamma'|=3\\\Gamma'\neq\Gamma}}\Delta_{\Gamma'}\cos\theta_{\Gamma\Gamma'}.
\]
Combining this with the first identity in \eqref{tetrahedron geometry} yields the second one.

Similarly, for each active triple $\Gamma$, the inward unit conormals $\eta_{ij,\Gamma}$ of the triangle $\operatorname{conv} \{d_i:i\in\Gamma\}$ satisfy
\begin{equation}\label{triangle balance}
\sum_{\substack{i<j\\\{i,j\}\subset\Gamma}}|d_{ij}|\eta_{ij,\Gamma}=0,\qquad
\sum_{\substack{i<j\\\{i,j\}\subset\Gamma}}|d_{ij}|h_{ij,\Gamma}=0.
\end{equation}
The first identity follows from the divergence theorem on the triangle $\operatorname{conv}
\{d_i:i\in\Gamma\}$. Every $x\in\bigcap_{i\in\Gamma}K_i$ satisfies $\eta_{ij,\Gamma}\cdot x=h_{ij,\Gamma}$, so averaging over this intersection gives $h_{ij,\Gamma}=\eta_{ij,\Gamma}\cdot c_\Gamma$ and hence the second identity.

We now prove \eqref{cycle target}. Given $\mathbf j\in\ker\partial_1$, by \eqref{cycle filling}, there exists a $2$-chain $\lambda=\sum_\Gamma\lambda_\Gamma\Gamma$ such that $\partial_2\lambda=\mathbf j$. In particular, $j_{ij}=\sum_{\Gamma\supset\{i,j\}} \varepsilon_{ij,\Gamma}\lambda_\Gamma.$ In \eqref{face-test}, choose
\[
t_{ij,\Gamma}:=\frac{|d_{ij}|\varepsilon_{ij,\Gamma}\lambda_\Gamma}{q_\Gamma},\qquad
u_{ij,\Gamma}:=\frac{\varepsilon_{ij,\Gamma}\lambda_\Gamma}{q_\Gamma},
\]
and write $u_{ij}=(u_{ij,\Gamma})_\Gamma$. Since $\mu_{ij}-c_\Gamma\in d_{ij}^\perp$ and $\partial_1\partial_2=0$ implies $\sum_{\substack{i<j\\\{i,j\}\subset\Gamma}} \varepsilon_{ij,\Gamma}d_{ij}=0,$ the sum of the linear terms in \eqref{face-test} becomes
\[
\begin{aligned}
2\sum_\Gamma\lambda_\Gamma \sum_{\substack{i<j\\\{i,j\}\subset\Gamma}} \varepsilon_{ij,\Gamma}\mathbf S d_{ij}\cdot(\mu_{ij}-c_\Gamma)=2\sum_{i<j}j_{ij}\mathbf S d_{ij}\cdot\mu_{ij} =2\mathbf j\cdot \mathbf g,
\end{aligned}
\]
where $\mathbf g$ is as defined after \eqref{equality with sup}. Moreover, since $\sum_{\Gamma\supset\{i,j\}}q_\Gamma t_{ij,\Gamma}=|d_{ij}|j_{ij},$ the last term in \eqref{face-test} becomes
\[
-\frac{\rho_{ij}}{|d_{ij}|\cH^{n-1}(\Sigma_{ij})}\left(\sum_{\Gamma\supset\{i,j\}}q_\Gamma t_{ij,\Gamma}\right)^2=-\frac{j_{ij}^2}{A_{ij}},
\]
where $A_{ij}$ is defined in \eqref{def of uca}. Summing \eqref{face-test} over all active edges and using
$t_{ij}=|d_{ij}|u_{ij}$, we obtain
\begin{equation}\label{key inequality 2}
\mathcal K(\mathbf S)\geq 2\mathbf j\cdot \mathbf g-\sum_{i<j}\frac{j_{ij}^2}{A_{ij}}
+\frac12\sum_{i<j}|d_{ij}|u_{ij}^\top(\mathcal F_{ij})_{hh}u_{ij}.
\end{equation}

\begin{lemma}
For every $2$-chain $\lambda\in C_2(N;\R)$, we have
\begin{equation}\label{tetrahedron factorization}
\sum_{i<j}|d_{ij}|u_{ij}^\top(\mathcal F_{ij})_{hh}u_{ij}=-\sum_{\substack{\vartheta\in N\\|\vartheta|=4}}
\frac{2I_\vartheta}{3W_\vartheta}\left(\sum_{\substack{\Gamma\subset\vartheta\\|\Gamma|=3}}
\varepsilon_{\Gamma,\vartheta}
\frac{\Delta_\Gamma}{q_\Gamma}\lambda_\Gamma \right)^2.
\end{equation}
\end{lemma}

\begin{proof}
For each fixed $\Gamma$, the sum arising from the first diagonal term in \eqref{entries of F} vanishes:
\[
-\frac{2\lambda_\Gamma^2}{q_\Gamma}\sum_{\substack{i<j\\\{i,j\}\subset\Gamma}}|d_{ij}|h_{ij,\Gamma}=0
\]
by \eqref{triangle balance}. We group the remaining terms by active quadruples $\vartheta$. For each triangular face $\Gamma\subset\vartheta$,
the sum of the diagonal terms is
\[
\begin{aligned}
-I_\vartheta\frac{\lambda_\Gamma^2}{q_\Gamma^2}\sum_{\substack{\Gamma'\subset\vartheta,\ |\Gamma'|=3\\
                 \Gamma'\neq\Gamma}}|d_{ij}|\cot\theta_{\Gamma\Gamma'}
=-\frac{2I_\vartheta}{3W_\vartheta}\frac{\Delta_\Gamma^2\lambda_\Gamma^2}{q_\Gamma^2},
\end{aligned}
\]
where $\{i,j\}=\Gamma\cap\Gamma'$ in each summand, and the equality follows from \eqref{tetrahedron geometry}.

For two distinct triangular faces $\Gamma,\Gamma'\subset\vartheta$ with $\Gamma\cap\Gamma'=\{i,j\}$, the identity $\partial_2\partial_3=0$ gives $\varepsilon_{ij,\Gamma}\varepsilon_{\Gamma,\vartheta}
+\varepsilon_{ij,\Gamma'}\varepsilon_{\Gamma',\vartheta}=0,$ or equivalently, $\varepsilon_{ij,\Gamma}\varepsilon_{ij,\Gamma'}=-\varepsilon_{\Gamma,\vartheta}
\varepsilon_{\Gamma',\vartheta}.$ Thus, by \eqref{entries of F} and \eqref{tetrahedron geometry}, the sum of the mixed terms associated with
$\Gamma$ and $\Gamma'$ is
\[
\begin{aligned}
\frac{2|d_{ij}|I_\vartheta}{\sin\theta_{\Gamma\Gamma'}}
\frac{\varepsilon_{ij,\Gamma}\varepsilon_{ij,\Gamma'}
\lambda_\Gamma\lambda_{\Gamma'}}{q_\Gamma q_{\Gamma'}}=
-\frac{4I_\vartheta}{3W_\vartheta} \varepsilon_{\Gamma,\vartheta}\varepsilon_{\Gamma',\vartheta} \frac{\Delta_\Gamma\Delta_{\Gamma'}
\lambda_\Gamma\lambda_{\Gamma'}}{q_\Gamma q_{\Gamma'}}.
\end{aligned}
\]
Combining the diagonal and mixed terms for each $\vartheta$, we obtain
\[
\sum_{i<j}|d_{ij}|u_{ij}^\top(\mathcal F_{ij})_{hh}u_{ij}=-\sum_{\substack{\vartheta\in N\\|\vartheta|=4}}
\frac{2I_\vartheta}{3W_\vartheta}\left(\sum_{\substack{\Gamma\subset\vartheta\\|\Gamma|=3}}
\varepsilon_{\Gamma,\vartheta}\frac{\Delta_\Gamma}{q_\Gamma}\lambda_\Gamma\right)^2,
\]
which proves \eqref{tetrahedron factorization}.
\end{proof}

We choose $\lambda\in C_2(N;\R)$ by solving the minimization problem
\[
\min_{\partial_2\lambda=\mathbf j} \frac12\sum_\Gamma \frac{\Delta_\Gamma}{q_\Gamma}\lambda_\Gamma^2.
\]
By \eqref{cycle filling}, the set $\{\lambda\in C_2(N;\R):\partial_2\lambda=\mathbf j\}$ is nonempty. Since $\Delta_\Gamma/q_\Gamma>0$, the function $\lambda\mapsto\frac12\sum_\Gamma \frac{\Delta_\Gamma}{q_\Gamma}\lambda_\Gamma^2$ is strictly convex and tends to $+\infty$ as $|\lambda|\to\infty$. Hence there exists a unique minimizer.

For any $\beta\in C_3(N;\R)$, we have $\partial_2(\lambda+t\partial_3\beta)=\mathbf j$ since $\partial_2\partial_3=0$. By the minimality of $\lambda$, we have
\[
0=\left.\frac{\dd}{\dd t}\right|_{t=0}\frac12\sum_\Gamma\frac{\Delta_\Gamma}{q_\Gamma}
\big(\lambda_\Gamma+t(\partial_3\beta)_\Gamma\big)^2=\sum_\Gamma\frac{\Delta_\Gamma}{q_\Gamma} \lambda_\Gamma(\partial_3\beta)_\Gamma.
\]
Taking $\beta=\vartheta$ for each active quadruple $\vartheta$, we obtain $\sum_{\substack{\Gamma\subset\vartheta\\|\Gamma|=3}}\varepsilon_{\Gamma,\vartheta} \frac{\Delta_\Gamma}{q_\Gamma}\lambda_\Gamma=0.$ Consequently, by \eqref{tetrahedron factorization}, $\sum_{i<j}|d_{ij}|u_{ij}^\top (\mathcal F_{ij})_{hh}u_{ij}=0.$ Combining this with \eqref{key inequality 2} yields \eqref{cycle target}, and hence \eqref{key inequality} holds under the genericity condition \eqref{generic condition}.

\begin{proof}[Proof of Theorem~\ref{Gram concavity}]
Above, we have proved \eqref{key inequality} under the genericity condition, without assuming $\nabla_a\Psi(\D,a)=v$. To remove the genericity assumption, fix an affinely independent site matrix $\D$. By the definition of $L_I$ in \eqref{def of LI}, $\operatorname{dist}(0,L_I)^2-1$ is a polynomial in $a$, which equals $-1$ at $a=0$. Hence its zero set has empty interior in $E$. Since there are only finitely many subsets $I$, generic offsets form a dense subset of $E$.

Let $a\in E$ be an arbitrary offset vector yielding positive cell volumes. By continuity of the cell volumes,
there exists a sequence of generic offsets $a_\nu\to a$ such that all cell volumes remain positive.
Denote by $K_{i,\nu}$ the convex bodies corresponding to $(\D,a_\nu)$. Using the parametrization
\[
x=-\frac{a_{ij,\nu}}{|d_{ij}|^2}d_{ij}+\rho_{ij,\nu}y,\qquad y\in d_{ij}^\perp,\quad |y|\leq1,
\]
and the dominated convergence theorem, we obtain
\[
\cH^n(K_{i,\nu}\cap K_{j,\nu})\longrightarrow\cH^n(K_i\cap K_j)\qquad\text{for all }i<j.
\]
Here affine independence ensures that the limiting additional cutting hyperplanes have zero $\cH^n$-measure in the $n$-dimensional parameter space $d_{ij}^\perp$.

By Lemma~\ref{Balanced hessian}, we have $D^2\Psi(\D,a_\nu)
\longrightarrow D^2\Psi(\D,a).$ Write
\[
D^2\Psi(\D,a_\nu)[(\mathbf S\D,b),(\mathbf S\D,b)]=\alpha_\nu+2\ell_\nu\cdot b+b^\top \mathbf L_\nu b,
\]
where $b\in E$ denotes a variation of $a_\nu$, $\ell_\nu\in E$ and $\mathbf L_\nu=D_{aa}^2\Psi(\D,a_\nu)|_E$. By the continuity of the Hessian, $\alpha_\nu\to\alpha, \ell_\nu\to\ell, \mathbf L_\nu\to \mathbf L,$ where $\alpha,\ell,\mathbf L$ are the corresponding quantities at $(\D,a)$. Since $\mathbf L$ is positive definite on $E$, we also have $\mathbf L_\nu^{-1}\to \mathbf L^{-1}$. Consequently,
\[
\mathcal E_\nu(\mathbf S)=\alpha_\nu-\ell_\nu^\top \mathbf L_\nu^{-1}\ell_\nu
\longrightarrow \alpha-\ell^\top \mathbf L^{-1}\ell=\mathcal E(\mathbf S).
\]
Passing to the limit in \eqref{key inequality} for $(\D,a_\nu)$, we obtain
\[
\begin{aligned}
\mathcal E(\mathbf S)=\lim_{\nu\to\infty}\mathcal E_\nu(\mathbf S)\leq\lim_{\nu\to\infty}
\sum_{i<j}\frac{\cH^n(K_{i,\nu}\cap K_{j,\nu})}{|d_{ij}|} |\boldsymbol{\Pi}_{ij}\mathbf S d_{ij}|^2=\sum_{i<j}\frac{\cH^n(K_i\cap K_j)}{|d_{ij}|}|\boldsymbol{\Pi}_{ij}\mathbf S d_{ij}|^2.
\end{aligned}
\]
Here the sums are taken over all pairs $i<j$, including inactive edges, whose contributions vanish. This establishes \eqref{key inequality} without the genericity condition.

Combining \eqref{second variation} and \eqref{key inequality} at the balancing offset $a=a(\D)$, we obtain
\[
D^2H_v(\mathbf Q)[\mathbf A,\mathbf A]\leq0 \qquad\text{for every symmetric operator } \mathbf A:E\to E.
\]
Thus, $H_v$ is concave on the interior of $\mathcal S_+(E)$. For arbitrary centered site matrices $\D_1,\D_2$,
\eqref{balanced support} gives
\[
|\Phi_v(\D_1)-\Phi_v(\D_2)| \leq\sigma(\Sph^n)\max_i|d_{1,i}-d_{2,i}|.
\]
Moreover, since
\[
\max_i(d_i\cdot x+a_i) \geq\sum_{i=1}^q\frac{v_i}{\sigma(\Sph^n)}
(d_i\cdot x+a_i),
\]
integration gives $\Psi(\D,a)\geq a\cdot v$, and hence $\Phi_v(\D)\geq0$.

Fix a linear isometric embedding $\iota:E\to\R^{n+1}$. For every $\mathbf Q\in\mathcal S_+(E)$, we have $H_v(\mathbf Q)=\Phi_v(\iota \mathbf Q^{1/2})^2,$ where $\mathbf Q^{1/2}$ is extended by zero on $E^\perp$. By Lemma~\ref{Balanced hessian} and the smoothness of the matrix square-root map on $\operatorname{int}\mathcal S_+(E)$, $H_v$ is $C^2$ on $\operatorname{int}\mathcal S_+(E)$. By continuity of $\Phi_v$, $H_v$ is continuous and concave on $\mathcal S_+(E)$. Furthermore, by \eqref{balanced support},
\[
\Phi_v(t\D)=t\Phi_v(\D),\qquad H_v(t\mathbf Q)=tH_v(\mathbf Q) \qquad\text{for all }t\geq0.
\]

We next consider the second variation at $\mathbf Q^*=\mathbf{C}^\top \mathbf{C}$, taking $\D=-\mathbf{C}$ and $a=-\mathbf{k}$. Since all pair interfaces of the standard partition have positive measure, every edge is active by Lemma~\ref{Balanced hessian}. If $D^2H_v(\mathbf Q^*)[\mathbf A,\mathbf A]=0$, then
\eqref{second variation} and \eqref{key inequality} imply that
\[
\frac{d_{ij}\cdot \mathbf S d_{ij}}{|d_{ij}|^2}=\frac{\tr(\mathbf S\D\M^\top)}{\Phi_v(\D)}=:c_0 \qquad\text{for all }i<j.
\]
Equivalently,
\[
d_{ij}^\top(\mathbf S-c_0\mathbf I_W)d_{ij}=0 \qquad\text{for all }i<j.
\]
By affine independence, the vectors $d_{iq}$, $1\leq i\leq q-1$, form a basis of $W$. We have $d_{iq}^\top(\mathbf S-c_0\mathbf I_W)d_{iq}=0$,
and, since $d_{iq}-d_{jq}=d_{ij}$,
\[
0=d_{ij}^\top(\mathbf S-c_0\mathbf I_W)d_{ij}=-2d_{iq}^\top(\mathbf S-c_0\mathbf I_W)d_{jq}\qquad\text{for }1\leq i<j\leq q-1.
\]
It follows that $\mathbf S=c_0\mathbf I_W$ and hence $\mathbf A=2\D^\top \mathbf S\D=2c_0\mathbf Q^*$. Therefore,
\begin{equation}\label{strictness}
D^2H_v(\mathbf Q^*)[\mathbf A,\mathbf A]<0 \qquad\text{whenever }\mathbf A\notin\R \mathbf Q^*.
\end{equation}

Finally, by concavity and homogeneity,
\[
H_v(\mathbf Q)\leq H_v(\mathbf Q^*)+DH_v(\mathbf Q^*)[\mathbf Q-\mathbf Q^*] =DH_v(\mathbf Q^*)[\mathbf Q].
\]
If equality holds for some $\mathbf Q\in\mathcal S_+(E)$, concavity implies that $t\mapsto H_v(\mathbf Q^*+t(\mathbf Q-\mathbf Q^*))$ is affine on $[0,1]$. In particular,
\[
D^2H_v(\mathbf Q^*)[\mathbf Q-\mathbf Q^*,\mathbf Q-\mathbf Q^*]=0.
\]
By \eqref{strictness}, $\mathbf Q-\mathbf Q^*\in\R \mathbf Q^*$. Since $\mathbf Q\in\mathcal S_+(E)$, we have $\mathbf Q=c\mathbf Q^*$ for some $c\geq0$. Conversely, homogeneity gives equality for every $\mathbf Q=c\mathbf Q^*$ with $c\geq0$. This completes the proof.
\end{proof}

As an application of the Gram concavity established in Theorem~\ref{Gram concavity}, we obtain the following sharp first-moment inequality.
\begin{theorem}\label{Moment theorem}
Let $n\geq2$, $2\leq q\leq n+2$, and let $\Omega=(\Omega_1,\ldots,\Omega_q)$ be a measurable
partition of $\Sph^n$ with volume vector $v \in\Delta_q(s_n).$ Write $J:=J_q^S$ for the standard spherical perimeter profile. For this partition, set
\[
M_i:=\int_{\Omega_i}x\,\dd\sigma,\qquad \M:=(M_1,\ldots,M_q),\qquad \mathbf{B}(v):=-D^2J(v),
\]
where $\mathbf B$ is the standard-model Hessian matrix in \eqref{First-moment identities}. Then
\begin{equation}\label{first moment inequality}
n^2\tr\big(\M \mathbf{B}(v)\M^\top\big)\leq (n-1)J(v).
\end{equation}
Equality holds if and only if $\Omega$ coincides, up to an orthogonal transformation, with the standard spherical partition of volumes $v$.
\end{theorem}

\begin{proof}
For any centered site matrix $\D$ and any $a\in E$, we have
\[
\begin{aligned}
\Psi(\D,a)\geq\sum_{i=1}^q\int_{\Omega_i}(d_i\cdot x+a_i)\,\dd\sigma(x)=\tr(\D^\top\M)+a\cdot v.
\end{aligned}
\]
Taking the infimum over $a\in E$ yields
\begin{equation}\label{trace inequality}
 \tr(\D^\top\M)\leq\Phi_v(\D).
\end{equation}

Set $\D^*=-\mathbf C$, where $\mathbf C$ is the standard-model site matrix in \eqref{parametrization}, and write $\mathbf{B}:=\mathbf{B}(v)$ for short. The balancing offset corresponding to $\D^*$ is $-\mathbf{k}$, and the associated partition is the standard spherical partition of volumes $v$. Using the standard-model first-moment matrix $\M^*$ from Section~\ref{sec:model}, we have
\[
\Phi_v(\D^*)=\tr((\D^*)^\top\M^*)=\frac{J(v)}{n}.
\]
Moreover, by \eqref{First-moment identities}, $\M^*=\frac{n-1}{n}\D^*\mathbf{B}^{-1}.$ Recall that $\mathbf Q^*=(\D^*)^\top\D^*$. For a centered variation $\dot{\D}$ of $\D^*$, set
$\dot{\mathbf Q}:=(\D^*)^\top\dot{\D}+\dot{\D}^\top\D^*$. Then
\[
\begin{aligned}
D\Phi_v(\D^*)[\dot{\D}]
&=\tr(\dot{\D}^\top\M^*)
=\frac{n-1}{2n}\tr(\mathbf{B}^{-1}\dot{\mathbf Q}),\\
DH_v(\mathbf Q^*)[\dot{\mathbf Q}]
&=2\Phi_v(\D^*)D\Phi_v(\D^*)[\dot{\D}]
=\frac{(n-1)J(v)}{n^2}\tr(\mathbf{B}^{-1}\dot{\mathbf Q}).
\end{aligned}
\]
By the concavity and homogeneity of $H_v$ in Theorem~\ref{Gram concavity}, we obtain
\begin{equation}\label{tangent of gram}
\begin{aligned}
\Phi_v(\D)^2=H_v(\D^\top\D)\leq DH_v(\mathbf Q^*)[\D^\top\D]=\frac{(n-1)J(v)}{n^2}\tr(\mathbf{B}^{-1}\D^\top\D).
\end{aligned}
\end{equation}

Now choose $\D=\M \mathbf{B}$, which is centered since $\mathbf{B}\one=0$. Set $s:=\tr(\M \mathbf{B}\M^\top)\geq0$. Then $\tr(\D^\top\M)=s$ and $ \tr(\mathbf{B}^{-1}\D^\top\D)=s.$ Combining \eqref{trace inequality} and \eqref{tangent of gram}, we obtain
\[
s^2\leq\Phi_v(\D)^2\leq\frac{(n-1)J(v)}{n^2}s,
\]
which proves \eqref{first moment inequality}.

Suppose that equality holds in \eqref{first moment inequality}. Then $s=(n-1)J(v)/n^2>0$, and equality holds in both \eqref{trace inequality} and \eqref{tangent of gram}. By Theorem~\ref{Gram concavity}, we have $\D^\top\D=c\mathbf C^\top\mathbf C$ for some $c>0$. Using \eqref{Trace identities}, we obtain
\[
\frac{(n-1)J(v)}{n^2}=s=\tr(\mathbf B^{-1}\D^\top\D)=c\tr(\mathbf B^{-1}\mathbf C^\top\mathbf C)=\frac{cJ(v)}{n-1},
\]
which implies $c=(n-1)^2/n^2$. Hence there exists $\mathbf U\in O(n+1)$ such that $\D=-\frac {n-1}n \mathbf U\mathbf C.$ The unique balancing offset is therefore $a=-\frac {n-1}n \mathbf{k}$.

Since equality holds in \eqref{trace inequality}, we have
\[
\begin{aligned}
0=\Phi_v(\D)-\tr(\D^\top\M)=\sum_{i=1}^q\int_{\Omega_i}\left[\max_j(d_j\cdot x+a_j)-(d_i\cdot x+a_i)\right]\,\dd\sigma.
\end{aligned}
\]
As each integrand is nonnegative, it follows that
\[
d_i\cdot x+a_i=\max_j(d_j\cdot x+a_j) \qquad\text{for a.e. }x\in\Omega_i.
\]
Since the pairwise equality sets have zero spherical measure,
\[
\Omega_i=\{x\in\Sph^n:d_i\cdot x+a_i>d_j\cdot x+a_j\text{ for all }j\neq i\}=\mathbf U\Omega_i^*,
\]
where $\Omega^*$ is the standard spherical partition of volumes $v$.

Conversely, if $\Omega=\mathbf U\Omega^*$, then $\M=\mathbf U\M^*$, and by \eqref{First-moment identities} and \eqref{Trace identities},
\[
\tr(\M\mathbf B\M^\top)=\frac{(n-1)^2}{n^2}\tr(\mathbf B^{-1}\mathbf C^\top\mathbf C)=\frac{(n-1)J(v)}{n^2},
\]
which completes the proof.
\end{proof}

\section{The spherical comparison}\label{sec:spherical}
We first establish a differential inequality along the conformal orbit of a cluster and then use it to prove Theorem~\ref{thm:spherical} by induction on the number of cells.

\subsection{The conformal orbit}
Equip the open unit ball $\B^{n+1}$ with the Poincar\'e metric
\[
g_{\Hyp^{n+1}}=\frac{4|\dd z|^2}{(1-|z|^2)^2}.
\]
For convenience, we write $\Hyp:=\Hyp^{n+1}$ throughout this section. For $z\in\B^{n+1}$ and $x\in\Sph^n$, define the M\"obius transformation $T_z:\Sph^n\to\Sph^n$ and its conformal factor $K(z,x)$ by
\begin{equation}\label{def of TK}
T_z(x):=\frac{(1-|z|^2)(x-z)}{|x-z|^2}-z, \qquad K(z,x):=\frac{1-|z|^2}{|x-z|^2}.
\end{equation}
Let $\Omega=(\Omega_1,\ldots,\Omega_q)$ be a finite-perimeter cluster on $\Sph^n$ with positive cell volumes. By the area formula for reduced boundaries under diffeomorphisms \cite[Proposition~17.1]{Maggi}, applied in local coordinates, and the identity $T_z^*g_{\Sph^n}=K(z,\cdot)^2g_{\Sph^n}$, we have
\begin{equation}\label{def of V and A}
\begin{aligned}
V_i(z):=\sigma(T_z(\Omega_i))=\int_{\Omega_i}K(z,x)^n\,\dd\sigma(x),\quad A(z):=P(T_z(\Omega)) =\sum_{i<j}\int_{\Sigma_{ij}}K(z,x)^{n-1}\,\dd\cH^{n-1}(x),
\end{aligned}
\end{equation}
which are the volumes and perimeter of $T_z(\Omega)$. Since $K$ and all its $z$-derivatives are bounded uniformly in $x\in\Sph^n$ when $z$ ranges over a compact subset of $\B^{n+1}$, we have
$V_i,A\in C^\infty(\B^{n+1})$.

For each fixed $x\in\Sph^n$, direct computation gives $|\nabla_{\Hyp}\log K|^2=1$ and  $\Delta_{\Hyp}\log K=-n.$ Hence, for any $s\in\R$,
\[
\Delta_{\Hyp}K^s=K^s\left(s\Delta_{\Hyp}\log K+s^2|\nabla_{\Hyp}\log K|^2\right)=s(s-n)K^s.
\]
Taking $s=n$ and $s=n-1$, respectively, we obtain $\Delta_{\Hyp}V_i=0$ and $(\Delta_{\Hyp}+n-1)A=0$. With respect to the orthonormal frame $e_\alpha:=\frac{1-|z|^2}{2}\partial_{z_\alpha}$ for $\alpha=1,\ldots,n+1$, a direct computation gives $e_\alpha\log K(z,x)=(T_z(x))_\alpha$.
Set
\[
M_i(z):=\int_{T_z(\Omega_i)}y\,\dd\sigma,\qquad \M(z):=(M_1(z),\ldots,M_q(z)).
\]
Differentiating $V_i$ and changing variables, we obtain
\[
\begin{aligned}
e_\alpha V_i(z)=n\int_{\Omega_i}K(z,x)^n e_\alpha\log K(z,x)\,\dd\sigma(x)=n\int_{T_z(\Omega_i)}y_\alpha\,\dd\sigma(y)=n(M_i(z))_\alpha.
\end{aligned}
\]
Let $V(z):=(V_1(z),\ldots,V_q(z))^\top\in\Delta_q(s_n)$ and recall $\mathbf B(v)=-D^2J_q^S(v)$ from \eqref{First-moment identities}. Since $\Delta_{\Hyp}V_i=0$, the chain rule gives
\[
\begin{aligned}
\Delta_{\Hyp}\left(J_q^S\circ V\right)=\sum_{\alpha=1}^{n+1} D^2J_q^S(V(z))[e_\alpha V,e_\alpha V]=-n^2\tr\left(\M(z)\mathbf B(V(z))\M(z)^\top\right).
\end{aligned}
\]
Define $u(z):=A(z)-J_q^S(V(z)).$ Applying Theorem~\ref{Moment theorem} to $T_z(\Omega)$ and using $(\Delta_{\Hyp}+n-1)A=0$, we obtain
\begin{equation}\label{conformal inequality}
\begin{aligned}
(\Delta_{\Hyp}+n-1)u=n^2\tr\left(\M(z)\mathbf B(V(z))\M(z)^\top\right)-(n-1)J_q^S(V(z))\leq0.
\end{aligned}
\end{equation}

Set $w:=u_-=\max\{-u,0\}$. By Kato's inequality \cite[Theorem 5.7]{BMS},
\begin{equation}\label{negative part}
(\Delta_{\Hyp}+n-1)w\geq-\chi_{\{u<0\}}(\Delta_{\Hyp}+n-1)u \geq0
\end{equation}
in the distributional sense. Since $u$ is smooth, $w$ is locally Lipschitz. Moreover,
\[
0\leq w(z)\leq J_q^S(V(z)) \leq\max_{v\in\overline{\Delta_q(s_n)}}J_q^S(v)<\infty,
\]
where the last inequality follows from \eqref{holder continuous}.

To prove that $w\equiv0$, we first establish the following comparison lemma. Set $\mathscr L:=\Delta_{\Hyp}+n-1$.
\begin{lemma}\label{comparison lemma}
Let $n\geq2$ and let $w\in C(\Hyp)\cap W^{1,2}_{\mathrm{loc}}(\Hyp)$ be a bounded, nonnegative function satisfying $\mathscr Lw\geq0$ in the distributional sense. Let $F\subset\Sph^n$ be a closed set with $\cH^{n-1}(F)=0$. Suppose that, for every compact subset $K_0\subseteq\Sph^n\setminus F$,
\begin{equation}\label{boundary decay}
w\big(\tanh(\rho/2)\theta\big)=O_{K_0}(e^{-(n-1)\rho})
\qquad\text{as }\rho\to\infty,
\end{equation}
uniformly for $\theta\in K_0$.
Then $w\equiv0$ on $\Hyp$.
\end{lemma}

\begin{proof}
We first prove that $w(o)=0$, where $o$ denotes the origin of $\Hyp$. Let $\varepsilon>0$. Since $F$ is compact and $\cH^{n-1}(F)=0$, there exist finitely many open spherical caps $C_j$ of geodesic radii $\alpha_j\in(0,\pi/4)$ such that
\[
F\subseteq\bigcup_j C_j,\qquad \sum_j\alpha_j^{n-1}<\varepsilon.
\]
Let $P_j\subset\Hyp$ be the unique totally geodesic hyperplane with $\partial_\infty P_j=\partial C_j$, where $\partial_\infty$ denotes the ideal boundary (see \cite[Section 2.3]{EFM}). Let $t_j$ denote the signed distance to $P_j$, positive on the side containing $o$. Set
\[
D:=\bigcap_j\{t_j>0\},\qquad H:=\sum_j\operatorname{sech}^{n-1} t_j.
\]
Using $|\nabla_{\Hyp}t_j|=1$ and $\Delta_{\Hyp}t_j=n\tanh t_j$, we obtain $\mathscr L(\operatorname{sech}^{n-1} t_j)=0$ and $\mathscr L H=0$. Moreover, $H\geq1$ on $\partial D\cap\Hyp$. Since $\cosh t_j(o)=1/\sin\alpha_j$, we have
\[
H(o)=\sum_j\sin^{n-1}\alpha_j \leq\sum_j\alpha_j^{n-1}<\varepsilon.
\]

Let $\rho(z):=\operatorname{dist}_{\Hyp}(o,z)$ and define
the radial function
\begin{equation}\label{radial comparison function}
\varphi(\rho):=
\begin{cases}
\displaystyle
\frac{n-1}{(\sinh\rho)^{n-1}}
\int_0^\rho(\sinh t)^{n-2}\,\dd t,&\rho>0,\\[6pt]
1,&\rho=0.
\end{cases}
\end{equation}
We also write $\varphi(z)=\varphi(\rho(z))$, which defines a smooth, strictly positive function on $\Hyp$. We obtain
\begin{equation}\label{phi equation}
\mathscr L\varphi
=\varphi''+n\coth\rho\,\varphi'+(n-1)\varphi=0.
\end{equation}
The identity also holds at $o$ by smoothness. Moreover, as $\rho\to\infty$,
\begin{equation}\label{phi asymptotics}
\varphi(\rho)\sim
\begin{cases}
2\rho e^{-\rho},&n=2,\\[2pt]
\displaystyle\frac{2(n-1)}{n-2}e^{-\rho},&n>2.
\end{cases}
\end{equation}
Let $M:=\sup_{\Hyp}w$ and define
$f:=(w-MH)/\varphi$. Since $\mathscr Lw\geq0$,
$\mathscr LH=0$ and $\mathscr L\varphi=0$, we have
\begin{equation}\label{weak inequality for f}
0\leq\varphi\mathscr L(w-MH)
=\varphi\mathscr L(\varphi f)
=\operatorname{div}_{\Hyp}
(\varphi^2\nabla_{\Hyp}f)
\end{equation}
in the distributional sense on $D$. Since $H\geq1$ on $\partial D\cap\Hyp$, we have $f\leq0$ on $\partial D\cap\Hyp$.

Moreover, the closure of $D$ in $\overline{\B^{n+1}}$ intersects $\Sph^n$ only in $\Sph^n\setminus\bigcup_j C_j$. Since $F\subseteq\bigcup_j C_j$, there exists a compact subset $K_0\subseteq\Sph^n\setminus F$ such that
\[
z=\tanh(\rho/2)\theta\in D,\quad \rho\ \text{sufficiently large} \quad\Longrightarrow\quad \theta\in K_0.
\]
By \eqref{boundary decay} and \eqref{phi asymptotics}, for all sufficiently large $\rho(z)$ with $z\in D$,
\[
f(z)\leq\frac{w(z)}{\varphi(z)}
\leq C_{K_0}
\begin{cases}
\rho(z)^{-1},&n=2,\\
e^{-(n-2)\rho(z)},&n>2.
\end{cases}
\]
Consequently, 
\[
\limsup_{\substack{z\in D\\\rho(z)\to\infty}}f(z)\leq0.
\]
Thus, for any $\eta>0$, the function $(f-\eta)_+$ has compact support in $D$ and belongs to $W^{1,2}_0(D)$. Testing \eqref{weak inequality for f} with $(f-\eta)_+$, we obtain
\[
0\leq-\int_D\varphi^2
|\nabla_{\Hyp}(f-\eta)_+|^2
\,\dd\operatorname{vol}_{\Hyp}\leq0.
\]
Since $\varphi>0$ and $(f-\eta)_+$ has compact support in $D$, we conclude that $(f-\eta)_+\equiv0$. Letting $\eta\downarrow0$ gives $f\leq0$ in $D$. In particular,
\[
0\leq w(o)\leq MH(o)\leq M\varepsilon.
\]
Since $\varepsilon>0$ is arbitrary, $w(o)=0$.

Finally, for any $z_0\in\Hyp$, choose an isometry $T:\Hyp\to\Hyp$ with $T(z_0)=o$. Let $\widetilde w:=w\circ T^{-1}$ and $\widetilde F:=T_\infty(F)$, where $T_\infty$ denotes the boundary extension of $T$ to $\Sph^n$. Since $T_\infty$ is a M\"obius transformation \cite[Theorem 4.5.2]{Ratcliffe}, it is a smooth diffeomorphism of $\Sph^n$. In particular, $\cH^{n-1}(\widetilde F)=0$. Moreover, by the triangle inequality,
\[
\left|\rho(T^{-1}z)-\rho(z)\right|\leq\operatorname{dist}_{\Hyp}(z_0,o).
\]
Together with the continuity of the boundary extension, this ensures that $\widetilde w$ satisfies \eqref{boundary decay} on every compact subset of $\Sph^n\setminus\widetilde F$. Thus, $\widetilde w$ and $\widetilde F$ satisfy all the hypotheses of the lemma, and the argument proving vanishing at the origin gives $w(z_0)=\widetilde w(o)=0.$ Since $z_0\in\Hyp$ is arbitrary, we conclude that $w\equiv0$ on $\Hyp$.
\end{proof}

\subsection{Comparison inequality and equality}
\begin{proof}[Proof of Theorem~\ref{thm:spherical}]
We fix $n\geq2$ and proceed by induction on the number $q$ of cells. The case $q=2$ is the classical spherical isoperimetric inequality and its equality case (see \cite[Section 5.5, (5.35)]{Fusco2015}). Suppose that the inequality holds for $(q-1)$-clusters, where $3\leq q\leq n+2$.

Fix $v\in\Delta_q(s_n)$. By \cite[Theorem~2.3]{MNActa}, choose a perimeter-minimizing cluster $\Omega=(\Omega_1,\ldots,\Omega_q)$ with $\sigma(\Omega_i)=v_i$ for all $i$. We choose the open representatives of the cells as in \cite[Theorem~2.4(i)]{MNActa}. Set
\[
\Sigma:=\bigcup_{i=1}^q\partial\Omega_i,\qquad \Sigma^1:=\bigcup_{i<j}\Sigma_{ij}.
\]
By \cite[Theorem~2.4(i)--(ii) and (2.4)]{MNActa}, $\Sigma^1$ is a smooth hypersurface relatively open in $\Sigma$, and exactly two cell closures meet at each point of $\Sigma^1$. Moreover, $\cH^{n-1}(\Sigma\setminus\Sigma^1)=0$.

Define
\[
F:=\bigcap_{i=1}^q\overline{\Omega_i}, \qquad d(\theta):=\max_{1\leq i\leq q} \operatorname{dist}_{\Sph^n}(\theta,\Omega_i), \qquad \text{for }\theta\in\Sph^n.
\]
Then $F$ is closed, $d$ is continuous, and $\{\theta\in\Sph^n:d(\theta)>0\}=\Sph^n\setminus F.$ Since $q\geq3$, the above regularity properties imply that
\begin{equation}\label{exceptional null}
 F\subseteq\Sigma\setminus\Sigma^1, \qquad \cH^{n-1}(F)=0.
\end{equation}

Write $z=r\theta$ with $r\in[0,1)$ and $\theta\in\Sph^n$, and set
\[
\rho:=\operatorname{dist}_{\Hyp}(o,z), \qquad \delta:=e^{-\rho}=\frac{1-r}{1+r}.
\]
For $x\in\Sph^n$, letting $t:=\operatorname{dist}_{\Sph^n}(x,\theta)$, we have
\[
K(r\theta,x)=\frac{\delta}{\delta^2+(1-\delta^2)\sin^2(t/2)}\leq C\frac{\delta}{\delta^2+t^2}
\]
for some absolute constant $C>0$. Using spherical polar coordinates, for any $0<d\leq\pi$, we obtain
\[
\begin{aligned}
\int_{\operatorname{dist}_{\Sph^n}(x,\theta)\geq d}
K(r\theta,x)^n\,\dd\sigma(x)\leq C_n\delta^n
\int_d^\pi\frac{\sin^{n-1}t}{(\delta^2+t^2)^n}\,\dd t\leq C_n\delta^n\int_d^\infty t^{-n-1}\,\dd t
\leq C_n\left(\frac{\delta}{d}\right)^n.
\end{aligned}
\]
Combining this with $\int_{\Sph^n}K(z,x)^n\,\dd\sigma(x)=s_n$, we obtain
\begin{equation}\label{kernel tail}
\int_{\operatorname{dist}_{\Sph^n}(x,\theta)\geq d} K(r\theta,x)^n\,\dd\sigma(x) \leq C_n\min\left\{1,\left(\frac{\delta}{d}\right)^n\right\},
\end{equation}
after enlarging $C_n$ if necessary.

Let $K_0\subseteq\Sph^n\setminus F$ be a nonempty compact set. By continuity of $d$, we have $d_0:=\min_{\theta\in K_0}d(\theta)>0.$ For each $\theta\in K_0$, there exists an index $i$ such that
$\operatorname{dist}_{\Sph^n}(\theta,\Omega_i)\geq d_0$. By \eqref{kernel tail}, we obtain
\[
\min_{1\leq i\leq q}V_i(r\theta)\leq C_n\left(\frac{\delta}{d_0}\right)^n\leq C_{K_0}e^{-n\rho}.
\]
For each $z=r\theta$ with $\theta\in K_0$, choose $i$ such that $V_i(z)=\min_k V_k(z)$ and fix $j\neq i$. Merging the cell $T_z(\Omega_i)$ into $T_z(\Omega_j)$ gives a $(q-1)$-cluster with volume vector $V(z)^{i\to j}$ and total perimeter at most $A(z)$. By the induction hypothesis, 
\[
A(z)\geq J_{q-1}^S\left(V(z)^{i\to j}\right).
\]
Combining this with \eqref{deletion profile}, we obtain
\[
w(z)=\left(J_q^S(V(z))-A(z)\right)_+\leq C_{n,q}V_i(z)^{(n-1)/n}\leq C_{K_0}e^{-(n-1)\rho}.
\]
The preceding estimate verifies \eqref{boundary decay}. Together with \eqref{negative part} and \eqref{exceptional null}, Lemma~\ref{comparison lemma} yields $w\equiv0$ on $\Hyp$. Since $T_0=\operatorname{Id}_{\Sph^n}$, we obtain \begin{equation}\label{The spherical multi-bubble inequality}
P(\Omega)=A(0)\geq J_q^S(V(0))=J_q^S(v).
\end{equation}
The standard spherical cluster attains this lower bound, completing the induction.

It remains to characterize the equality case. Suppose that $\Omega$ is a finite-perimeter cluster of volumes $v$ satisfying $P(\Omega)=J_q^S(v)$. Applying \eqref{The spherical multi-bubble inequality} to $T_z(\Omega)$ for every $z\in\Hyp$, we have
\[
u(z)=A(z)-J_q^S(V(z))\geq0, \qquad u(0)=0.
\]
By \eqref{conformal inequality},
\[
\Delta_{\Hyp}u\leq-(n-1)u\leq0 \qquad\text{on }\Hyp.
\]
The strong minimum principle therefore implies $u\equiv0$ on $\Hyp$. Evaluating \eqref{conformal inequality} at $z=0$, we obtain
\[
n^2\tr\big(\M(0)\mathbf B(v)\M(0)^\top\big) =(n-1)J_q^S(v).
\]
By the equality characterization in Theorem~\ref{Moment theorem}, $\Omega$ coincides, up to an orthogonal transformation, with the standard spherical cluster of volumes $v$.

Conversely, every standard spherical cluster of volumes $v$ has perimeter $J_q^S(v)$ by definition. This completes the proof of Theorem~\ref{thm:spherical}.
\end{proof}

\section{The Euclidean comparison}\label{sec:euclidean}

We now turn to the proof of Theorem~\ref{thm:euclidean}. Recall that $J^E_k(v)$ is the perimeter of the standard Euclidean $k$-bubble  of volumes $v\in(0,\infty)^k$; existence and uniqueness in the standard class are due to Montesinos Amilibia~\cite{Montesinos} (see also \cite[Remark~3.41]{MNPlateau}).

\subsection{Perimeter comparison}
Milman and Neeman observed that the spherical multi-bubble inequality implies its Euclidean counterpart via stereographic projection and rescaling \cite[Section~13.5]{MNPlateau}. Here, we make the asymptotic estimates explicit, as they will also be needed to establish rigidity.

Fix $v\in(0,\infty)^k$, set $q=k+1$, and let $\Omega$ be a perimeter-minimizing $k$-bubble in $\R^n$ of volumes $v$. By \cite[Theorems~2.3--2.4]{MNActa}, we may assume that the cells are open, the finite-volume cells are bounded, and the union of all cell boundaries is bounded.

Let $N_0=(0,\ldots,0,1)$ and denote by $\mathscr S:\R^n\to\Sph^n\setminus\{N_0\}$ the inverse stereographic projection given by
\begin{equation}\label{stereographic}
\mathscr S(x)=\left(\frac{2x}{1+|x|^2},\frac{|x|^2-1}{1+|x|^2}\right),\qquad x\in\R^n.
\end{equation}
For $\varepsilon>0$, denote by $V^\varepsilon=(V_1^\varepsilon,\ldots,V_q^\varepsilon)^\top$ and $A^\varepsilon$ the volume vector and total perimeter of the spherical cluster $\mathscr S(\varepsilon\Omega)$, respectively. Here and below, the missing point $N_0$ is assigned to the exterior cell. The map $x\mapsto\mathscr S(\varepsilon x)$ has conformal factor $2\varepsilon/(1+\varepsilon^2|x|^2)$. Thus,
\[
\begin{aligned}
V_i^\varepsilon=\int_{\Omega_i}
\left(\frac{2\varepsilon}{1+\varepsilon^2|x|^2}\right)^n\,\dd x,\quad \text{for }1\leq i\leq k,\qquad A^\varepsilon=\sum_{i<j}\int_{\Sigma_{ij}} \left(\frac{2\varepsilon}{1+\varepsilon^2|x|^2}\right)^{n-1}\,\dd\cH^{n-1}.
\end{aligned}
\]
Since the finite-volume cells and all interfaces are bounded, as $\varepsilon\to0$, we have
\begin{equation}\label{euclidean expansion}
\begin{aligned}
V_i^\varepsilon=(2\varepsilon)^n v_i+O(\varepsilon^{n+2}),
\quad \text{for } 1\leq i\leq k,\qquad
A^\varepsilon =(2\varepsilon)^{n-1}P(\Omega)+O(\varepsilon^{n+1}),
\end{aligned}
\end{equation}
and $V_{k+1}^\varepsilon=s_n-\sum_{i=1}^k V_i^\varepsilon$.

Let $\Omega^*$ be a standard Euclidean $k$-bubble of volumes $v$, and denote by $\widetilde V^\varepsilon$ the volume vector of $\mathscr S(\varepsilon\Omega^*)$. Since Euclidean dilations correspond to M\"obius transformations under stereographic projection, $\mathscr S(\varepsilon\Omega^*)$ is a standard spherical cluster. Applying the same expansions as in \eqref{euclidean expansion} to $\Omega^*$, we obtain
\[
\|V^\varepsilon-\widetilde V^\varepsilon\|_1=O(\varepsilon^{n+2})\qquad \text{and} \qquad J_{k+1}^S(\widetilde V^\varepsilon)=(2\varepsilon)^{n-1}J_k^E(v)+O(\varepsilon^{n+1}).
\]
Combining these estimates with \eqref{holder continuous}, we obtain
\begin{equation}\label{EPL}
J_{k+1}^S(V^\varepsilon)=J_{k+1}^S(\widetilde V^\varepsilon)+O(\varepsilon^{(n+2)(n-1)/n})=(2\varepsilon)^{n-1}J_k^E(v)+O(\varepsilon^{n+1-2/n}).
\end{equation} 

By Theorem~\ref{thm:spherical}, $A^\varepsilon\geq J_{k+1}^S(V^\varepsilon)$. Combining \eqref{euclidean expansion} with \eqref{EPL}, dividing by $(2\varepsilon)^{n-1}$, and letting $\varepsilon\downarrow0$, we obtain
\[
P(\Omega)\geq J_k^E(v).
\]
The standard Euclidean cluster attains this lower bound, which establishes the Euclidean multi-bubble inequality.

\subsection{Equality}
For the rigidity statement, we need the following quantitative lower bound. 

\begin{lemma}\label{positive comparison lemma}
Let $n\geq2$. Suppose that $u\in C^2(\Hyp^{n+1})$ is nonnegative and satisfies
\[
(\Delta_{\Hyp^{n+1}}+n-1)u\leq0\qquad\text{on }\Hyp^{n+1}.
\]
Then either $u\equiv0$, or there exist constants $c,R_0>0$ such that
\[
u(z)\geq c(\sinh\rho(z))^{-(n-1)} \qquad\text{whenever }\rho(z)\geq R_0,
\]
where $\rho(z):=\operatorname{dist}_{\Hyp^{n+1}}(o,z)$.
\end{lemma}

\begin{proof}
All differential operators in this proof are taken with respect to the hyperbolic metric. Recall that $\mathscr L=\Delta_{\Hyp^{n+1}}+n-1$ and
set $G(\rho):=(\sinh\rho)^{-(n-1)}$. The radial Laplacian formula gives $\mathscr LG=0$ for  $\rho>0.$ Suppose that $u\not\equiv0$. Since $\Delta_{\Hyp^{n+1}}u\leq-(n-1)u\leq0$, the strong minimum principle implies that $u>0$. Fix $R_0>0$. By compactness of the geodesic sphere $\{\rho=R_0\}$, choose $c>0$ such that
\[
u\geq cG\qquad\text{on }\{\rho=R_0\}.
\]

Let $\varphi$ be the positive radial function defined in
\eqref{radial comparison function}.
By \eqref{phi equation}, $\mathscr L\varphi=0$. Set $h:=(u-cG)/\varphi$. Since $\mathscr L(u-cG)\leq0$, we obtain
\begin{equation}\label{inequality for h}
\Delta_{\Hyp^{n+1}}h+2\langle\nabla\log\varphi,\nabla h\rangle\leq0\qquad\text{on }\{\rho>R_0\}.
\end{equation}
By the choice of $c$, we have $h\geq0$ on $\{\rho=R_0\}$. Moreover, since $u\geq0$,
\[
h\geq-\frac{cG}{\varphi},\qquad\frac{G}{\varphi}=\frac{1}{(n-1)\int_0^\rho(\sinh t)^{n-2}\,\dd t}\longrightarrow0\qquad\text{as }\rho\to\infty.
\]
Hence $\liminf_{\rho(z)\to\infty}h(z)\geq0$.

Fix $\eta>0$. For every sufficiently large $R_1$, we have $h+\eta\geq0$ on both $\{\rho=R_0\}$ and $\{\rho=R_1\}$. By \eqref{inequality for h}, $h+\eta$ satisfies the same differential inequality. The minimum principle on the annulus $\{R_0<\rho<R_1\}$ therefore gives $h+\eta\geq0$ therein. Letting $R_1\to\infty$ and then $\eta\downarrow0$, we obtain $h\geq0$ on $\{\rho\geq R_0\}$. Consequently,
\[
u(z)\geq cG(\rho(z))=c(\sinh\rho(z))^{-(n-1)}\qquad\text{for }\rho(z)\geq R_0,
\]
as required.
\end{proof}

We now use the above lemma to characterize the equality case in Theorem~\ref{thm:euclidean}. Suppose that $\Omega$ is a Euclidean $k$-bubble of volumes $v$ satisfying $P(\Omega)=J_k^E(v)$. Since $\Omega$ is perimeter-minimizing, we may choose, as before, the open representatives of its cells, so that the finite-volume cells and all interfaces are bounded.

Set $\widehat\Omega:=\mathscr S(\Omega)$, and define $V$ and $A$ by \eqref{def of V and A}, with $\Omega$ replaced by $\widehat\Omega$. Define
\[
u(z):=A(z)-J_{k+1}^S(V(z)).
\]
By Theorem~\ref{thm:spherical} and \eqref{conformal inequality}, we have
\[
u\geq0,\qquad (\Delta_{\Hyp^{n+1}}+n-1)u\leq0 \qquad\text{on }\Hyp^{n+1}.
\]

Consider the geodesic ray $z=rN_0$, where $r=\tanh(\rho/2)$, and set $\varepsilon=e^{-\rho}=(1-r)/(1+r)$. By \eqref{stereographic},
\[
|\mathscr S(x)-rN_0|^2=\frac{(1+r)^2+(1-r)^2|x|^2}{1+|x|^2}.
\]
By \eqref{def of TK}, we obtain
\begin{equation*}
K(rN_0,\mathscr S(x))\,\frac{2}{1+|x|^2}=\frac{2\varepsilon}{1+\varepsilon^2|x|^2}.
\end{equation*}
Thus, the maps $T_{rN_0}\circ\mathscr S$ and $x\mapsto\mathscr S(\varepsilon x)$ have the same conformal factor, yielding $V(rN_0)=V^\varepsilon$ and $A(rN_0)=A^\varepsilon$. Combining \eqref{euclidean expansion} with \eqref{EPL} and using $P(\Omega)=J_k^E(v)$, we obtain
\[
\begin{aligned}
0\leq u(rN_0)=A^\varepsilon-J_{k+1}^S(V^\varepsilon)=O(\varepsilon^{n+1-2/n})=o(e^{-(n-1)\rho})\qquad\text{as }\rho\to\infty.
\end{aligned}
\]
Since $(\sinh\rho)^{-(n-1)}\sim 2^{n-1}e^{-(n-1)\rho}$, Lemma~\ref{positive comparison lemma} implies that $u\equiv0$ on $\Hyp^{n+1}$. Evaluating at $z=0$ gives
\[
P(\widehat\Omega)=A(0)=J_{k+1}^S(V(0)).
\]
By the equality characterization in Theorem~\ref{thm:spherical}, $\widehat\Omega$ coincides with a standard spherical cluster.

Since the finite-volume cells of $\Omega$ are bounded, there exists an open neighborhood $U$ of $N_0$ disjoint from $\widehat\Omega_i$ for all $1\leq i\leq k$. As the corresponding cells of the standard spherical cluster are open and agree with $\widehat\Omega_i$ up to null sets, their closures are also disjoint from $U$. Thus $N_0$ lies in the interior of the exterior cell. Applying $\mathscr S^{-1}$, we conclude that $\Omega$
is a standard Euclidean $k$-bubble up to null sets. The uniqueness of standard Euclidean bubbles of prescribed volumes \cite{Montesinos} yields the equality characterization in Theorem~\ref{thm:euclidean}.
The converse follows from the definition of $J_k^E$.

\section*{Acknowledgement}

The author is grateful to his advisor, Professor Bang-Xian Han, for helpful discussions during the development of this work, and to Professor Frank Morgan for his valuable comments and suggestions on the first draft. The AI tool ChatGPT (OpenAI) was used in the preparation of this manuscript. The author has reviewed all AI-assisted content and takes full responsibility for the final manuscript.

\end{document}